\documentclass[11pt,reqno]{amsart}
\usepackage[T1]{fontenc}
\usepackage{lmodern,mathtools,amssymb}
\usepackage[expansion=false]{microtype}
\usepackage[letterpaper,margin=1in]{geometry}
\usepackage{xcolor}
\usepackage[hidelinks]{hyperref}
\hypersetup{pdftitle={The diameter problem for words under insertions and deletions}}

\newtheorem{theorem}{Theorem}[section]
\newtheorem{lemma}[theorem]{Lemma}
\newtheorem{corollary}[theorem]{Corollary}
\newenvironment{poc}{\begin{proof}[Proof of claim]}{\end{proof}}

\DeclareMathOperator{\ed}{ed}
\DeclareMathOperator{\LCS}{LCS}
\newcommand{\Sig}{\Sigma_q}
\newcommand{\eqdef}{\triangleq}

\newcommand{\bc}{\boldsymbol{c}}

\newcommand{\be}{\boldsymbol{e}}
\newcommand{\bu}{\boldsymbol{u}}
\newcommand{\bv}{\boldsymbol{v}}
\newcommand{\bw}{\boldsymbol{w}}
\newcommand{\bx}{\boldsymbol{x}}
\newcommand{\by}{\boldsymbol{y}}
\newcommand{\bz}{\boldsymbol{z}}
\newcommand{\bA}{\boldsymbol{A}}
\newcommand{\bB}{\boldsymbol{B}}
\newcommand{\bC}{\boldsymbol{C}}

\newcommand{\bL}{\boldsymbol{L}}

\newcommand{\bP}{\boldsymbol{P}}
\newcommand{\bQ}{\boldsymbol{Q}}
\newcommand{\bR}{\boldsymbol{R}}

\newcommand{\bT}{\boldsymbol{T}}
\newcommand{\bU}{\boldsymbol{U}}
\newcommand{\bV}{\boldsymbol{V}}
\newcommand{\bW}{\boldsymbol{W}}
\newcommand{\bY}{\boldsymbol{Y}}

\newcommand{\bmu}{\boldsymbol{\mu}}

\newcommand{\cA}{\mathcal{A}}
\newcommand{\cB}{\mathcal{B}}
\newcommand{\cF}{\mathcal{F}}
\newcommand{\cG}{\mathcal{G}}
\newcommand{\cI}{\mathcal{I}}
\newcommand{\cJ}{\mathcal{J}}
\newcommand{\cU}{\mathcal{U}}

\newcommand{\Z}{\mathbb{Z}}

\DeclarePairedDelimiter{\abs}{\lvert}{\rvert}
\DeclarePairedDelimiter{\set}{\lbrace}{\rbrace}
\DeclarePairedDelimiter{\parenv}{(}{)}
\DeclarePairedDelimiter{\floor}{\lfloor}{\rfloor}
\DeclarePairedDelimiter{\ceil}{\lceil}{\rceil}

\title[An Exact Insertion--Deletion Diameter Theorem]
{An Exact Diameter Theorem for the Insertion--Deletion Metric}
{
\author{
Wenjun Yu, Gennian Ge, and Moshe~Schwartz}%
\thanks{Wenjun Yu is with the State Key Laboratory of Integrated Services Networks, Xidian University, Xi'an 710071, China, and with the Institute of Mathematics and Interdisciplinary Sciences, Xidian University, Xi'an 710126, China (e-mail: yuwenjun@xidian.edu.cn).}
\thanks{Gennian Ge is with the School of Mathematical Sciences, Capital Normal University, Beijing 100048, China (e-mail: gnge@zju.edu.cn).
}%
\thanks{Moshe Schwartz is with the Department of Electrical and Computer Engineering, McMaster University, Hamilton, ON, L8S 4K1, Canada
   (e-mail: schwartz.moshe@mcmaster.ca).}%
}
\date{}

\begin{document}
\begin{abstract}
Let two words be adjacent if one is obtained from the other by
deleting a letter. For fixed $q\ge2$ and $D\ge1$ and all sufficiently
large $n$, we determine the largest size of a family of $q$-ary
words of length $n$ and diameter at most $2D$ in this graph.
It equals the largest number of length-$n$ words in a mixed ball
of radius $D$ centered at a word.
For $q\ne D+1$ every extremal family arises in this way and the
center is unique. For $q\ge D+1$ the maximum is
$\sum_{j=0}^D\binom nj\parenv{q-1}^j$.
At $q=D+1$ there are also extremal families contained in no ball
of radius $D$. The proof uses a Helly property for sets of possible
centers and relates the number of exceptional words to periodic
factors of the center.

\end{abstract}

\maketitle

\section{Introduction}

Let $q\ge2$, $1\le D\le n$, $\Sig=\set{0,\ldots,q-1}$ and
$t=n-D$. The diameter problem in Hamming space asks for the
maximum size of a family $\cA\subseteq\Sig^n$ in which any two
members agree in at least $t$ coordinates. In the language of
intersection theorems, this is the Erd\H{o}s--Ko--Rado problem
for integer sequences~\cite{FF,FT}. Kleitman~\cite{Kleitman}
settled the binary case (see also~\cite{HKP} for an algebraic
proof). For general $q$, Ahlswede, Cai and Zhang~\cite{ACZ}
proposed prescribing the letters in $t+2a$ coordinates and
allowing at most $a$ disagreements there. Ahlswede and
Khachatrian~\cite{AK} proved that this construction is optimal
for a suitable $a$. In particular, for $D\ge2$, fixing $t$
coordinates gives a maximum family of size $q^D$ precisely when
$q\ge t+1$~\cite{AK,FT}.

We study the diameter problem under insertions and deletions.
These operations preserve the relative order of the surviving
letters but may change their positions. Let $A_q\parenv{n,D}$
denote the maximum size of a family $\cA\subseteq\Sig^n$ in
which any two members have a common subsequence of length $t$.
Equivalently, each member of $\cA$ can be obtained from any
other by at most $D$ deletions and $D$ insertions. The order of the letters is a central difficulty in proving an
upper bound. In Hamming space the correspondence between positions
is fixed. Here each pair requires an order-preserving matching.
Each match restricts all subsequent matches, and the positions
used in one word may depend on the other. Moreover, repeated
letters can give many embeddings of the same subsequence. Even
a simultaneous permutation of the coordinates in all words can
change the diameter.

Write $\bu\preceq\bv$ if $\bu$ is a subsequence of $\bv$ and
let $\LCS\parenv{\bu,\bv}$ be the length of a longest common
subsequence. For $\boldsymbol{x},\by\in\Sig^n$, the fixed-length
Levenshtein distance
$d_F\parenv{\boldsymbol{x},\by}=n-\LCS\parenv{\boldsymbol{x},\by}$
is half their distance in the graph defined in the abstract.
A family as above has $d_F$-diameter at most $D$ and is also
called an \emph{anticode} of diameter at most $D$. Thus $A_q\parenv{n,D}$ is the maximum size of a subset of
$\Sig^n$ of diameter at most $D$ under the metric $d_F$.

Let $D_a\parenv{\bw}$ and $I_b\parenv{\bw}$ be the sets of
distinct words obtained from $\bw$ by $a$ deletions and $b$
insertions, respectively. For $a,b\ge0$ with $a+b\le D$ and
$\abs{\bw}=n+a-b$, define the \emph{mixed ball}
\begin{equation}\label{eq:ball}
 E_{a,b}\parenv{\bw}=\bigcup_{\bu\in D_a\parenv{\bw}}I_b\parenv{\bu}
  =\set{\by\in\Sig^n:\LCS\parenv{\bw,\by}\ge n-b}.
\end{equation}
Indeed, the intermediate word has length $\abs{\bw}-a=n-b$.
Cullina, Kulkarni and Kiyavash~\cite{CCKlong}
used these families as anticodes for binary words, and
Cullina~\cite{Cullina} extended the construction
to arbitrary alphabets.

For $a+b=D$, the center $\bw$ has length $n+a-b$, and every
word in the ball shares a subsequence of length $n-b$ with $\bw$. For $\boldsymbol{x},\by\in E_{a,b}\parenv{\bw}$
choose any such sets of positions $S_{\boldsymbol{x}},S_{\by}$.
Reading their intersection in order gives
\[
  \LCS\parenv{\bx,\by}
 \ge \abs{S_{\bx}\cap S_{\by}}
 \ge 2\parenv{n-b}-\parenv{n+a-b}
 =n-a-b=n-D.
\]
In general the same count gives $d_F\parenv{\boldsymbol{x},\by}\le D$,
so every mixed ball is an anticode. The two special cases
$E_{0,D}\parenv{\bw}=I_D\parenv{\bw}$ and $E_{a,a}\parenv{\bw}$
give a pure insertion ball and an ordinary $d_F$-ball of radius $a$,
respectively. For $a+b=D$, the mixed ball in \eqref{eq:ball} consists of the
words of length $n$ in the ball of radius $D$ about $\bw$.
Write
\[
 B_q\parenv{n,D}=
 \max_{0\le a\le D}\ \max_{\bw\in\Sig^{n+2a-D}}
     \abs{E_{a,D-a}\parenv{\bw}}.
\]
For every word $\bu$ of length $n-b$, the insertion formula
\cite[Section~2]{HR} gives $ \abs{I_b\parenv{\bu}}=J_b
 \eqdef\sum_{j=0}^{b}\binom nj\parenv{q-1}^j.$ The construction gives $A_q\parenv{n,D}\ge B_q\parenv{n,D}$.

\begin{theorem}\label{thm:main}
Fix integers $q\ge2$ and $D\ge1$. For all sufficiently large $n$,
\[
 A_q\parenv{n,D}=B_q\parenv{n,D}
 =\max_{0\le a\le D}\ \max_{\bw\in\Sig^{n+2a-D}}
 \abs{E_{a,D-a}\parenv{\bw}}.
\]
\begin{enumerate}
\item If $q\ne D+1$, each maximum anticode $\cA$ has a unique
representation $\cA=E_{a,D-a}\parenv{\bw}$ by a pair $\parenv{a,\bw}$
in the displayed maximum. In particular, for $q\ge D+2$ the maximum
is $J_D$ and the maximum families are exactly the balls $I_D\parenv{\bw}$
with $\bw\in\Sig^{n-D}$. Thus there are $q^{n-D}$ distinct
maximum families in this range.
\item If $q=D+1$, the maximum is $J_D$. For $\parenv{q,D}=\parenv{2,1}$,
Section~\ref{sec:binary-one} gives a recursion for all maximum families.
\end{enumerate}
\end{theorem}

In the Hamming diameter problem, any two members agree in at
least $n-D$ coordinates. For $D\ge2$, there exists an extremal
family whose members all agree on the same $n-D$ coordinates
if and only if $q\ge n-D+1$~\cite{AK,FT}. In our problem, any two members share a subsequence of length
$n-D$. For fixed $q,D$ and all sufficiently large $n$, there
exists an extremal family with a common subsequence of length
$t$ if and only if $q\ge D+1$. Moreover, every extremal
family has such a common subsequence if and only if $q\ge D+2$. At $q=D+1$ some extremal families lie in no mixed ball
(see Theorem~\ref{thm:binary-one} and Corollary~\ref{cor:critical-example}).
For $q=D+1\ge3$, every extremal family can nevertheless be
obtained from an insertion ball by replacing at most $n+1$ words
(see Theorems~\ref{thm:large-alphabet} and~\ref{thm:critical}). When $q\le D$, Theorem~\ref{thm:main} gives the maximum in
terms of the largest mixed ball. Its leading term can be
determined for every $q$ and $D$. Let $c_a=\parenv{q-1}^b/(a!\,b!)$
for $a+b=D$. Then
\begin{equation}\label{eq:asymp}
 B_q\parenv{n,D}=\parenv{c_{q,D}+o\parenv{1}}n^D,\text{ where }
 c_{q,D}=\max_{a+b=D}\frac{\parenv{q-1}^b}{a!\,b!}.
\end{equation}

The binary mixed-ball construction of~\cite{CCKlong} and
its $q$-ary extension~\cite{Cullina} give the lower
bound in \eqref{eq:asymp}. Conversely, let $a+b=D$ and suppose that the center
$\bw$ has $r$ runs. By a bound of Cullina and Kiyavash~\cite{CK}, $\abs{E_{a,b}\parenv{\bw}}
 \le\binom{r+a-1}{a}J_b
 \le c_a n^D+O\parenv{n^{D-1}}.$
Maximizing over all centers and all choices of $a$ and $b$
gives the desired upper bound.

The value $c_{q,D}$ can be determined explicitly.
For sufficiently large $n$, every largest mixed ball
$E_{a,D-a}\parenv{\bw}$ must satisfy $c_a=c_{q,D}$.
For $0\le a<D$, we have
\[
 \frac{c_{a+1}}{c_a}
 =\frac{D-a}{\parenv{a+1}\parenv{q-1}}
 \ge1
 \text{ if and only if }
 a+1\le\frac{D+1}{q},
\]
with equality if and only if $a+1=\parenv{D+1}/q$.
Thus the sequence $c_0,\ldots,c_D$ is unimodal. Setting
$s=\floor{\parenv{D+1}/q}$, we obtain $c_{q,D}=c_s
 =\frac{\parenv{q-1}^{D-s}}{s!\parenv{D-s}!}$.
The maximum is attained uniquely at $a=s$ unless $q\mid D+1$,
in which case it is attained at both $a=s-1$ and $a=s$. In particular, $c_1/c_0=D/(q-1)$. Thus for $q\le D$, the maximum mixed ball is not an insertion ball. For $q\ge D+2$ only $a=0$
is possible. When $q=D+1$ and $D\ge2$,
the two leading coefficients $c_0,c_1$ coincide, but every ball
with $a=1$ has size strictly less than $J_D$. Thus $B_q\parenv{n,D}=J_D$ for $q\ge D+1$.

\subsection*{Proof outline}

Let $\cA$ be a maximum family of diameter at most $D$.
Although the sets $D_D\parenv{\by}$, $\by\in\cA$, intersect
pairwise, their total intersection may be empty. Indeed,
a common member would imply that $\cA$ is contained in an
insertion ball, but it is impossible for $q\le D$.

\medskip\noindent
\emph{Approximation by a mixed ball.}
Lemma~\ref{lem:near} shows that every family $\cA$ of diameter
at most $D$ is contained in a single mixed ball, apart from
$o\parenv{n^D}$ words. In particular, this determines the
leading term of $A_q\parenv{n,D}$ and reduces the exact
diameter problem to studying the words outside this ball. For any fixed $0<\varepsilon<1$, we discard
$O_{q,D,\varepsilon}\parenv{n^{D-1}}$ words and assign each
remaining word at most $2^D$ candidate centers of possibly
different lengths. Each candidate set is disjoint from at most
$2D\varepsilon\abs{\cA}$ others. The Helly property of the
nonempty sets and the bound on their sizes yield the desired ball.

Now let $\cA$ be a maximum family and take
$E=E_{a,b}\parenv{\bw}$ from Lemma~\ref{lem:near}.
Define $X=\cA\setminus E$ and $H=E\setminus\cA$. Then
\begin{equation}\label{eq:common-count}
 0\le \abs{\cA}-\abs{E} = \abs{X}-\abs{H}
 \le\abs{X}=o\parenv{n^D}.
\end{equation}

\medskip\noindent
\emph{Periodicity of the center.}
Suppose that $X\ne\emptyset$ and
$\parenv{q,D}\ne\parenv{2,1}$.
Lemma~\ref{lem:global-reduction} gives $q\ge3$.
Every factor of $\bw$ of length $\Omega\parenv{n}$ contains
a factor of length $\Omega\parenv{n}$ and least period
$3\le p\le5D$. We use this periodic structure twice. First, by adding or
removing whole periods from $\bw$, we can cover $X$ by a bounded number of balls of insertion--deletion radius $D-p+2$,
giving $\abs{X}=O\parenv{n^{D-p+2}}$.
Second, periodicity causes distinct choices of edits to
produce the same word in $E$. For $3\le q\le D$, counting
these repetitions gives a lower bound on
$B_q\parenv{n,D}-\abs{E}$, and hence on $\abs{X}$,
of the same order $n^{D-p+2}$.

\emph{Completing the proof.}
For $q=2$ and $D\ge2$, Lemma~\ref{lem:global-reduction}
immediately gives $X=\emptyset$. Then $\cA = E$. The case $q=2$ and $D=1$ is settled by a recursion in Section~\ref{sec:binary-one}.

For $q\ge D+1$, the restrictions on the period imply
$q\le p\le D+1$. Thus $X=\emptyset$ unless $q=D+1$.
In the $q=D+1$ case, $X$ is contained in a single
one-deletion ball, which allows us to construct an
injection from $X$ to $H$. Then $\abs{E}  \leq \abs{\cA} = \abs{E} + \abs{X} - \abs{H} \leq \abs{E}$.

For $3\le q\le D$, comparing the leading coefficients
of the upper and lower bounds on $\abs{X}$ yields a
contradiction. Hence $X=\emptyset$.

\subsection*{Notation and elementary facts}
Write $\bw=w_1\cdots w_m$ for a word of length $m$. For integers $i\le j$ let $[i,j]=\set{i,\ldots,j}$. Write $\bw[i:j]=w_i\cdots w_j$, empty for
$i>j$. A factor is a contiguous substring, and a run is a maximal
constant factor. A positive integer $p$ is a period of $\bw$ if
$w_i=w_{i+p}$ whenever $1\le i\le \abs{\bw}-p$. Edit positions refer to the source word. An
insertion at $i$ precedes $w_i$, with $\abs{\bw}+1$ allowed at the end.

A matching of $\bu,\bv$ consists of positions $i_1<\cdots<i_\ell$ in $\bu$
and $j_1<\cdots<j_\ell$ in $\bv$ such that $u_{i_s}=v_{j_s}$ for
$1\le s\le\ell$.
Its cost is the number of omitted letters in the two words. The
minimum cost is the insertion--deletion distance $\ed\parenv{\bu,\bv}=\abs{\bu}+\abs{\bv}-2\LCS\parenv{\bu,\bv}.$
This equals the minimum number of insertions and deletions taking
$\bu$ to $\bv$, since the surviving source letters form a common
subsequence and conversely any common subsequence can be retained.
In particular, $\ed\parenv{\boldsymbol{x},\by}=2d_F\parenv{\boldsymbol{x},\by}$ for equal lengths. For
$\abs{\bw}=n+a-b$ and $\abs{\by}=n$ we have $\by\in E_{a,b}\parenv{\bw}\text{ if and only if }
 \ed\parenv{\bw,\by}\le a+b$,
also when $a+b<D$. 

The standard LCS recurrence~\cite[Eq.~(6)]{BEY} allows us to match
equal last letters. Iterating, and reversing both words for the
initial letters, gives
\begin{equation}\label{eq:cancel}
 \LCS\parenv{\bL\bu\bR,\bL\bv\bR}=\abs{\bL}+\LCS\parenv{\bu,\bv}+\abs{\bR},\text{ and } \ed\parenv{\bL\bu\bR,\bL\bv\bR}=\ed\parenv{\bu,\bv}.
\end{equation}
Throughout, $q$ and $D$ are fixed and $n$ tends to infinity.

\section{Approximation by a mixed ball}\label{sec:center}

We begin with a family of arbitrary size. Neither maximality nor
a lower bound on its size is assumed.

\begin{lemma}\label{lem:near}
For every nonempty $\cA\subseteq\Sig^n$ of diameter at most $D$,
there are integers $a,b\ge0$ with $a+b=D$ and a word
$\bv\in\Sig^{n+a-b}$ such that $\abs{\cA\setminus E_{a,b}\parenv{\bv}}=o\parenv{n^D}$.
\end{lemma}

\begin{proof}
Put $N=\abs{\cA}$ and fix $\bw\in\cA$ and $0<\varepsilon<1$.
We shall construct a subfamily $\cG\subseteq\cA$ and a mixed
ball $E_{a,b}\parenv{\bv}$ with $a+b=D$ such that
\[
 \abs{\cA\setminus\cG}\le C_{q,D,\varepsilon}n^{D-1},
 \text{ and }
 \abs{\cG\setminus E_{a,b}\parenv{\bv}}
 \le 2D\,2^D\varepsilon N.
\]
Combining these estimates gives $\abs{\cA\setminus E_{a,b}\parenv{\bv}}
 \le \abs{{\cA \setminus \cG}} + \abs{\cG\setminus E_{a,b}\parenv{\bv}} \leq C_{q,D,\varepsilon}n^{D-1}+2D\,2^D\varepsilon N$. 
Since every such mixed ball has size $O_{q,D}\parenv{n^D}$, fixing a sufficiently
small $\varepsilon$ first yields $N= \abs{\cA} \leq \abs{E_{a,b}\parenv{\bv}} + \abs{\cA\setminus E_{a,b}\parenv{\bv}} \leq O_{q,D}\parenv{n^{D}} + \frac{1}{2}N$, which shows $N=O_{q,D}\parenv{n^D}$. By taking $\varepsilon \to 0$, we immediately obtain $\abs{\cA\setminus E_{a,b}\parenv{\bv}} = o\parenv{n^D}$.

For each $\bu,\bv\in\cA$, fix a longest common
subsequence of length $\ell$, with positions
$p_1<\cdots<p_\ell$ in $\bu$ and
$q_1<\cdots<q_\ell$ in $\bv$.
Set $p_{\ell+1}=q_{\ell+1}=n+1$ and $\parenv{i_1,j_1}=\parenv{1,1}$.
For $1\le k\le M_0:=2n-\ell$, let $ s=\min\set{t:p_t\ge i_k,\ q_t\ge j_k}$
and define
\[
 \parenv{i_{k+1},j_{k+1}}=
 \begin{cases}
 \parenv{i_k+1,j_k},   & i_k<p_s,\\
 \parenv{i_k,j_k+1},   & i_k=p_s,\ j_k<q_s,\\
 \parenv{i_k+1,j_k+1}, & i_k=p_s,\ j_k=q_s.
 \end{cases}
\]
Let $\Delta_k=\parenv{i_{k+1}-i_k,j_{k+1}-j_k},~
 H=\set{k:\Delta_k\ne\parenv{1,1}}$
and $R\parenv{\bu,\bv}=\set{i_k:k\in H}\cap[1,n]$. Since $d_F\parenv{\bu,\bv}\le D$, 
$\abs{H}=\ed\parenv{\bu,\bv}\le2D$ and $\abs{i_k-j_k}\le D$. If $[p,r]\cap
R\parenv{\bu,\bv}=\emptyset$, then $\bu[p:r]$ occurs as a contiguous substring of both $\bu$ and $\bv$. Thus there exists one $s\in [-D,D]$ such that $\bu[p:r]=\bv[p+s:r+s]$.

For any $\by,\bw\in \cA$, define $R\parenv{\by}=R\parenv{\by,\bw}$.
Let $p_1\le\cdots\le p_M$ be the elements of the sets
$R\parenv{\by}$, $\by\in\cA$, counted with multiplicity
and arranged in non-decreasing order, then $M\leq 2DN$. Let $b_0=\ceil{\varepsilon N}$, $P=\set{p_{jb_0}:1\le j\le\floor{ M/b_0}}$, we have $ \abs{P}\le M/b_0\le 2D/\varepsilon$.
Remove the points of $P$ from $[1,n]$ and let $\cJ$ denote
the collection of resulting intervals. For each fixed
$J\in\cJ$, we have
\[
 \abs{\set{\by\in\cA:J\cap R\parenv{\by}\ne\emptyset}}
 \le \abs{\set{k:p_k\in J}}\le b_0-1<\varepsilon N .
\]


We divide each subinterval of a member of $\cJ$ into blocks,
leaving only $O_D\parenv{1}$ positions uncovered. The blocks
will be used to count the possible factors of $\by$ in Claim~A
and to compare shifts of $\bw$ in Claim~C. Fix $J\in\cJ$ and $I=[L,R]\subseteq J$. Set $l=L+3D+3$ and $u=R-3D-3$. If $l>u$, let
$\cB\parenv{I}=\emptyset$ and $U=I$. Otherwise, for any integers $s,t$ with $\abs{s},\abs{t}\le2D+1$, we define $H_{s,t}=\set{i\in[l,u]:w_{i+s}\ne w_{i+t}}$.
Let $M_I = \bigcup_{-(2D+1) \leq s,t \leq 2D+1} \set{\min H_{s,t}, \max H_{s,t}}$ consist of the least and greatest elements of all
nonempty $H_{s,t}$, and define $V_I=[l,u]\setminus
 \parenv*{\set{l,u}\cup\bigcup_{f\in M_I}[f-1,f+1]}$. Let $\cB\parenv{I}$ consist of the maximal intervals in $V_I$
of length at least three, and set
$U\eqdef I\setminus\bigcup_{B\in\cB\parenv{I}}B$.
At most $h=2+3\abs{M_I}$ positions were removed from $[l,u]$,
where $\abs{M_I}\le2\parenv{4D+3}^2$. After removing all intervals of length at most two, there are at most $h+1$ intervals, and each of length at least $3$. Thus $\abs{\cB\parenv{I}}\le h+1,\text{ and }
 \abs{U}\le 2\parenv{3D+3}+h+2\parenv{h+1}$.

We next verify the property needed in Claim C. For Claim C, note that $M_I\cap[x-1,r+1]=\emptyset$
for every $[x,r]\in\cB\parenv{I}$. Since $M_I$ contains
the minimum and maximum of every nonempty $H_{s,t}$,
we have 
\[
H_{s,t}\cap[l,x-1]=\emptyset \text{ or } H_{s,t}\cap[r+1,u]=\emptyset \text{ implies }  H_{s,t}\cap[x,r+1]=\emptyset.
\]
For any fixed $\by\in\cA$, we only consider the following interval $[x,r]\in \cB(I)$ such that 
\begin{equation}\label{eq:block-difference}
 \by[x:r]\ne\bw[x+s:r+s]\qquad\text{for every }\abs{s}\le2D.
\end{equation}
Then this interval $[x,r]$ satisfies $[x,r] \cap R(\by) \neq \emptyset$, since otherwise
$\by[x:r]=\bw[x+s:r+s]$ for some $\abs{s}\le D$.
The bound $2D$ allows for two successive shifts of size at most $D$,
first from $\by$ to $\bz$ and then from $\bz$ to $\bw$.
Let $\mathcal{F}_I$ consist of the words in $\cA$ for which
no interval in $\cB\parenv{I}$ satisfies \eqref{eq:block-difference}. Fix $\by\in\cA$ and process the intervals $J=[a,b]\in\cJ$
from left to right. Starting with $L=a$, find the smallest
right endpoint $t\in[L,b]$ such that some block in
$\cB\parenv{[L,t]}$ satisfies \eqref{eq:block-difference}.
Equivalently, $t=\min\set{j\in[L,b]:\by\notin\mathcal F_{[L,j]}}.$
If such a $t$ exists, select $I=[L,t]$ and the leftmost interval satisfying \eqref{eq:block-difference} in
$\cB\parenv{I}$. Replace $L$ by $t+1$ and repeat.
If no such $t$ exists or $L>b$, proceed to the next $J$.
Stop after selecting $D$ intervals or exhausting $\cJ$.

For each $\by\in\cA$, let $I_j=[L_j,t_j]$, $1\le j\le k$,
be the selected intervals in increasing order, where $0\le k\le D$.
Define $T\parenv{\by}=\set{t_1,\ldots,t_k}$ and $\cG=\set{\by\in\cA:\abs{T\parenv{\by}}=D}$.

\textbf{Claim A.} The size of $\cA\setminus\cG$ is
\begin{equation}\label{eq:short-count}
 \abs{\cA\setminus\cG}=O_{q,D,\varepsilon}\parenv{n^{D-1}}.
\end{equation}

\begin{poc}
Fix $I=[L,R]\subseteq J$, let $\cB\parenv{I}=\set{[x_1,r_1],\ldots,[x_m,r_m]}$, then $I=U\sqcup\bigsqcup_{i=1}^{m}[x_i,r_i]$. For each $\by\in\mathcal{F}_I$, $i\in [m]$ and $[x_i,r_i]\in\cB\parenv{I}$, there are $\abs{s_i}\le2D$ satisfies
$\by[x_i:r_i]=\bw[x_i+s_i:r_i+s_i]$. 
Thus $\by[L:R]$ is determined by $(s_1,\ldots,s_m)$ and
$(y_j)_{j\in U}$. Since $\abs{U},m=O_D\parenv{1}$, we have $\abs{\set{\by[L:R]:\by\in\mathcal F_I}}
\le q^{\abs{U}}(4D+1)^m
\le C_{q,D}$.

Fix $T\subseteq[1,n]\setminus P$ with $\abs{T}=k<D$ and let 
$\mathcal A_T=\set{\by\in\cA:T\parenv{\by}=T}$.
For each $J=[a,b]\in\cJ$, write $T\cap J=\set{t_1,\ldots,t_s}$ and $a-1\eqdef t_0<t_1<\cdots<t_s<t_{s+1}\eqdef b+1$. Let $\cI\parenv{T}$ be the collection of maximal intervals of
$[1,n]\setminus(P\cup T)$, we have
\[
\set{I\in\cI\parenv{T}:I\subseteq J}
=\set{[t_i+1,t_{i+1}-1]:
0\le i\le s,\ t_i+1<t_{i+1}}.
\]
By the minimality of $t_1,\ldots,t_s$, we have $\by\in\mathcal F_{[t_i+1,t_{i+1}-1]}$ for any $0\le i\le s$ and every $\by\in\mathcal A_T$. Consequently, $\mathcal A_T\subseteq
\bigcap_{I\in\cI\parenv{T}}\mathcal F_I$. Since $[1,n]=(P\cup T)\sqcup\bigsqcup_{I\in\cI\parenv{T}}I$, we obtain $\abs{\mathcal A_T}
\le q^{\abs{P}+k}C_{q,D}^{\abs{\cI\parenv{T}}}
\le q^{\abs{P}+k}C_{q,D}^{\abs{P}+k+1}
\le C'_{q,D,\varepsilon}.$
Summing over all $T$ with $\abs{T}<D$ gives
\[
\abs{\cA\setminus\cG}
\le C'_{q,D,\varepsilon}\sum_{k=0}^{D-1}\binom nk
=O_{q,D,\varepsilon}\parenv{n^{D-1}}.
\]
\end{poc}

Claim A gives the first estimate. Next For each $\by\in\cG$, we construct a set $S\parenv{\by}$ of candidate
centers by performing one insertion or deletion in each of its
$D$ selected intervals. Our goal is to find a center $\bv$ such that $\abs{\set{\by\in\cG:\bv\notin S\parenv{\by}}}
\le 2D\,2^D\varepsilon N$.
For $\by\in\cG$, write the selected intervals in increasing order as
$I_j=[L_j,t_j]$ for $j\in [D]$ and the corresponding inner interval as $[x_j,r_j]\in \cB(I_j)$. By construction, for every $1\le j\le D$,
\[
L_j<l_j=L_j+3D+3<x_j\le r_j<u_j=t_j-3D-3<t_j,
\]
and $t_j<L_{j+1}$ for every $1\le j<D$. For each $1\le j\le D$, let $Q_j$ consist of all words
$\bw[l_j+s:u_j+s+\delta]$ with $\abs{s}\le2D$ and
$\delta\in\set{-1,1}$ such that, for some $i\in[x_j,r_j]$,
\begin{equation}\label{eq:center-factor}
\bw[l_j+s:u_j+s+\delta]=
\begin{cases}
\by[l_j:i-1]\,\by[i+1:u_j], & \delta=-1,\\
\by[l_j:i-1]\,c\,\by[i:u_j], & \delta=1,\ c\in\Sigma_q.
\end{cases}
\end{equation}
All positions refer to the original word $\by$. Set $u_0=0$ and let
\[
 S\parenv{\by}=\set*{
 \parenv*{\prod_{j=1}^D \by[u_{j-1}+1:l_j-1]\,\bu_j}
 \by[u_D+1:n]:
 \bu_j\in Q_j\ \parenv{1\le j\le D}}.
\]
The product denotes concatenation in increasing order of $j$.
Since the $I_j$ are disjoint, the choices of $\bu_j$ are independent. Thus $S\parenv{\by}$ consists of all words obtained from $\by$
by performing one insertion or deletion satisfying
\eqref{eq:center-factor} in each of the $D$ selected intervals.

\medskip\noindent
\textbf{Claim B.} For every $\by\in\cG$, $\abs{\set{\bz\in\cG:S\parenv{\by}\cap S\parenv{\bz}=\emptyset}}
 \le2D\varepsilon N$.

\begin{poc}

Fix $\by\in\cG$. To ensure that the intervals selected for
$\by$ and $\bz$ are pairwise disjoint, we define $B_{\by}=
\bigcup_{\substack{J\in\cJ\\J\cap R\parenv{\by}\ne\emptyset}}
\set{\bz\in\cG:J\cap R\parenv{\bz}\ne\emptyset}$.
Since $\cJ$ consists of pairwise disjoint intervals, there are
at most $\abs{R\parenv{\by}}$ intervals that intersect
$R\parenv{\by}$. Hence $\abs{B_{\by}}
\le\abs{R\parenv{\by}}\varepsilon N
\le2D\varepsilon N$. Fix $\bz\in\cG\setminus B_{\by}$. Let $I_a$ and $I'_a$
be the intervals selected for $\by$ and $\bz$, respectively,
with corresponding inner intervals $[x_a,r_a]$ and $[x'_a,r'_a]$,
$1\le a\le D$.
Since $I_a\cap R\parenv{\by}\ne\emptyset,~
I'_a\cap R\parenv{\bz}\ne\emptyset$, no $J\in\cJ$ contains intervals selected for both words.
Hence the $2D$ selected intervals are pairwise disjoint. For the fixed longest common subsequence of $\by$ and $\bz$, let $\parenv{i_k,j_k}$
be the current positions in $\by$ and $\bz$, respectively,
at step $k$ of the above recurrence, and let $H$ consist of
the indices $k$ corresponding to insertions or deletions.
We shall show that the $2D$ sets 
\[ 
\set{k\in H:i_k\in[x_a,r_a]},\quad \set{k\in H:j_k\in[x'_a,r'_a]} \text{ with } 1\le a\le D,
\]
 are nonempty and pairwise disjoint. Let $[x,r]\subseteq I\subseteq J$ be an inner interval selected for
$\by$. Suppose $\set{k\in H:i_k\in[x,r]}=\emptyset$.
Let $i_{k_0}=x$ and $j_{k_0}=x+f$, where $\abs{f}\le D$.
Since $\Delta_k=\parenv{1,1}$ whenever $i_k\in[x,r]$, $i_{k_0+h}=x+h$ and $j_{k_0+h}=x+f+h$ for $0\le h\le r-x$. Consequently, 
\[
\by[x:r]=\bz[x+f:r+f],\qquad
[x+f,r+f]\subseteq[x-D,r+D]\subseteq I\subseteq J.
\] Since $J$ intersects with $R\parenv{\by}$, $[x+f,r+f] \cap R\parenv{\bz} = \emptyset$.
Applying the same observation to $\parenv{\bz,\bw}$ gives $\bz[x+r:r+g] = \bw[x+f+g:r+f+g]$ for some $\abs{g}\leq D$. Then $\by[x:r]=\bw[x+f+g:r+f+g]$ for some $\abs{f+g}\le2D$, which contradicts \eqref{eq:block-difference}. By the same argument, all $2D$ sets are nonempty. For each of these sets, both $i_k$ and $j_k$ lie in its interval $I$,
since $\abs{i_k-j_k}\le D$ and $[x-D,r+D]\subseteq I$ for every
selected interval. The $2D$ sets are therefore disjoint. Then
$2D\le\abs{H}=\ed\parenv{\by,\bz}\le2D$. Each set therefore contains exactly one index, and the $2D$ sets
partition $H$.

We now construct a word $\bv=\bc_1\cdots\bc_{M_0}$, where
\[
\bc_k=
\begin{cases}
y_{i_k}, & k\notin H,\\
\bz[j_k:j_{k+1}-1],
& k\in H,\ i_k\in[x_a,r_a]\text{ for some }a,\\
\by[i_k:i_{k+1}-1],
& k\in H,\ j_k\in[x'_a,r'_a]\text{ for some }a.
\end{cases}
\]
By construction, $\bv$ is obtained from $\by$ by one insertion or deletion in each of the $D$ blocks selected
for $\by$, and also from $\bz$ by one insertion or deletion in each
of the $D$ blocks selected for $\bz$.

To show that $\bv\in S\parenv{\by}$, fix $1\le a\le D$
and let $k_a$ be the unique index in $H$ with
$i_{k_a}\in[x_a,r_a]$. Let
$f=j_{k_a}-i_{k_a}$, so $\abs{f}\le D$.
Since there are no other steps in $H$ within $I_a$,
the definition of $\bv$ gives
\[
\begin{cases}
\by[l_a:i_{k_a}-1]\,\by[i_{k_a}+1:u_a]
=\bz[l_a+f:u_a+f-1], & \Delta_{k_a}=(1,0)\text{ i.e., deleting $y_{i_{k_a}}$},\\
\by[l_a:i_{k_a}-1]\,z_{i_{k_a}+f}\,\by[i_{k_a}:u_a]
=\bz[l_a+f:u_a+f+1], & \Delta_{k_a}=(0,1)\text{ i.e., inserting $z_{i_{k_a}+f}$}.
\end{cases}
\]
Let $\delta=-1$ and $1$ in the two cases, respectively.
Since $[l_a+f,u_a+f+\delta]\subseteq I_a\subseteq J,~J\cap R\parenv{\bz}=\emptyset$ for $\bz \notin B_{\by}$, 
there exists $\abs{g}\le D$ such that $\bz[l_a+f:u_a+f+\delta]
=\bw[l_a+f+g:u_a+f+g+\delta]$.
Taking $s=f+g$ in \eqref{eq:center-factor} yields $\bz[l_a+f:u_a+f+\delta]\in Q_a$.
This holds for every $1\le a\le D$, and hence
$\bv\in S\parenv{\by}$. By symmetry, $\bv\in S\parenv{\bz}$. Consequently, $ \set{\bz\in\cG:S\parenv{\by}\cap S\parenv{\bz}=\emptyset}
 \subseteq B_{\by}$. Together with $\abs{B_{\by}}\le 2D\varepsilon N$,
this proves Claim B. 
\end{poc}

\medskip\noindent
The center in Claim B may depend on the pair. To find one center
for many words, we show that pairwise intersection suffices for
the sets $S\parenv{\by}$ to have a common center.

\textbf{Claim C.} For every $\by\in\cG$, we have $\abs{S\parenv{\by}}\le 2^D$. Moreover, if $S_i\eqdef S\parenv{\by_i}\ne\emptyset$ for
$1\le i\le s$ are pairwise intersecting, then
$\bigcap_{i=1}^s S_i\ne\emptyset$.

\begin{poc}

We first show that the bound of $S(\by)$. Let $\parenv{s,\delta}$ and
$\parenv{t,\gamma}$ satisfy \eqref{eq:center-factor}.
Since all insertions and deletions occur in $[x,r]$, we have
\[
 \begin{aligned}
 \bw[l+s:u+s+\delta]
 &=\by[l:x-1]\bw[x+s:r+s+\delta]\by[r+1:u],\\
 \bw[l+t:u+t+\gamma]
 &=\by[l:x-1]\bw[x+t:r+t+\gamma]\by[r+1:u].
 \end{aligned}
\]
Hence $H_{s,t}\cap[l,x-1]=\emptyset$, $H_{s+\delta,t+\gamma}\cap[r+1,u]=\emptyset$.
Since $\abs{s},\abs{t},\abs{s+\delta},\abs{t+\gamma}
\le 2D+1$, the property of $H_{s,t}$ gives $w_{i+s}=w_{i+t},~
 w_{i+s+\delta}=w_{i+t+\gamma}$ for any $x\le i\le r+1$. Whenever $\delta=\gamma$, $\bw[x+s:r+s+\delta]=\bw[x+t:r+t+\delta]$, which implies
$\bw[l+s:u+s+\delta]=\bw[l+t:u+t+\delta]$.
Therefore, $\abs{Q_j}\le 2$ and $\abs{S\parenv{\by}}\le\prod_{j=1}^D\abs{Q_j}\le 2^D$.

For the intersection assertion we need the relation between
outputs of different lengths.
Suppose $\delta=-1$ and $\gamma=1$. The first equality at $i$ and the second at $i+1$ give $w_{i+t}=w_{i+s}=w_{i+t+2}$ for $x\le i\le r-1$.
Write $\bc=\bw[x+s:r+s-1]$ and $m=r-x\ge2$. The two outputs
on $[x,r]$ are therefore $\bc=c_1\cdots c_m$ and $\bw[x+t:r+t+1]=\bc\,c_{m-1}c_m$ with $ c_i=c_{i+2}$ for any $1\le i\le m-2$. In particular, the longer word repeats the last two letters of the shorter one. For a word $\bv$, let $p_i=\set{v_i,v_{i+1}}$ be a set for $1\le i<\abs{\bv}$. By combining consecutive identical pairs, we write $p_1\cdots p_{\abs{\bv}-1}=
 P_1^{m_1\parenv{\bv}}\cdots P_k^{m_k\parenv{\bv}}$, where $P_j\ne P_{j+1}$ and $m_j\parenv{\bv}\ge1$. Here $P_i$ is the pair repeated in the $i$th run, and $m_i\parenv{\bv}$ is the length of that run. Then the first letter and the pairs $p_1\ldots,p_{\abs{\bv}-1}$ determine $\bv$. 
 
 Fix a nonempty $S\parenv{\by}$. Choose the shortest word in each
$Q_j$ and denote the resulting runs by $P_1,\ldots,P_k$ and its lengths by $m_1,\ldots,m_k$. The longer word is obtained by replacing the substring
$\bc$ with $\bc\,c_{m-1}c_m$, which preserves the first letter
and the sequence $P_1,\ldots,P_k$, while increasing the length
of the run containing the internal pairs of $\bc$ by $2$. Let $e_j$ be the number of $Q_j$ whose longer word increases run $j$. Then we have \[
\set{\parenv{m_1\parenv{\bv},\ldots,m_k\parenv{\bv}}:\bv\in S\parenv{\by}}
 =\prod_{j=1}^k\set{m_j+2h:h\in[0,e_j]}.
\]

Since the first letter and the sequence $P_1,\ldots,P_k$ are fixed within each $S_i$, the pairwise intersection of the sets $S_i$ implies that these data are the same for all $i\in [s]$. For each $1\le j\le k$, let $M_j=\max_{1\le i\le s}\min_{\bv\in S_i}m_j\parenv{\bv}$,
and choose the index $a_j$ attaining this maximum.
For every $1\le i\le s$, take
$\bu\in S_i\cap S_{a_j}$. Then
\[
 \min_{\bv\in S_i}m_j\parenv{\bv}
 \le M_j
 =\min_{\bv\in S_{a_j}}m_j\parenv{\bv}
 \le m_j\parenv{\bu}.
\]
Since $\set{m_j\parenv{\bv}:\bv\in S_i}$ is an arithmetic
progression with common difference two, and
$M_j\equiv m_j\parenv{\bu}\pmod{2}$, we have $M_j\in\set{m_j\parenv{\bv}:\bv\in S_i}$ for every $i,j$. By the product formula, each
$S_i$ contains a word with run lengths $M_1,\ldots,M_k$.
Since these words also have the same first letter and the
same sequence $P_1,\ldots,P_k$, they coincide.
Thus $\bigcap_{i=1}^s S_i\ne\emptyset$.
\end{poc}

We combine Claims~B and~C to find a word $\bv$ that belongs to
$S\parenv{\by}$ for all but at most $2D\,2^D\varepsilon N$
words $\by\in\cG$. If $\abs{\cG}\le 2D\varepsilon N$, take any
$\bv\in\Sig^{n-D}$ and set $a=0$, $b=D$. Then $\abs{\cG\setminus E_{0,D}\parenv{\bv}}
 \le\abs{\cG}\le 2D\varepsilon N$.
Suppose henceforth that $\abs{\cG}>2D\varepsilon N$.
If $S\parenv{\by}=\emptyset$ for some $\by\in\cG$,
then Claim B gives $\abs{\cG}
 =\abs{\set{\bz\in\cG:
 S\parenv{\by}\cap S\parenv{\bz}=\emptyset}}
 \le 2D\varepsilon N$,
a contradiction. Thus every $S\parenv{\by}$ is nonempty.


Choose $\by_1\in\cG$
and write $S_i=S\parenv{\by_i}$, and $T_m=\bigcap_{i=1}^m S_i$. Once there is a $\by\in\cG$ such that $S\parenv{\by}\cap S_i\ne\emptyset$ for all $1\le i\le m$ and $T_m\not\subseteq S\parenv{\by}$, we will take $\by_{m+1}=\by$. The first condition preserves pairwise
intersection, so Claim C provides $T_{m+1}\ne\emptyset$. The second
gives $T_{m+1}\subsetneq T_m$. Thus $2^D\ge\abs{S_1}=\abs{T_1}>\cdots>\abs{T_m}\ge1$.

When the procedure stops after $m$ steps, here $m\leq 2^D$. For any $\bz\in \cG$ and fixed $\bv\in T_m$, if $S\parenv{\bz}$
intersects with every $S_i$ with $i\in [m]$, the stopping condition gives
$T_m\subseteq S\parenv{\bz}$. Taking the contrapositive yields $\set{\bz\in\cG:\bv\notin S\parenv{\bz}}
 \subseteq\bigcup_{i=1}^m
 \set{\bz\in\cG:S_i\cap S\parenv{\bz}=\emptyset}$.
By Claim B, $\set{\bz\in\cG:\bv\notin S\parenv{\bz}}$ has size at most
$m\cdot2D\varepsilon N\le2D\,2^D\varepsilon N$. For every $\by\in\cG$ with $\bv\in S\parenv{\by}$,
reversing the $D$ insertion and deletion operations gives
$\by\in E_{a,b}\parenv{\bv}$, where $a=\frac{D+\abs{\bv}-n}{2},~ b=\frac{D-\abs{\bv}+n}{2}$.
Consequently, $\abs{\cG\setminus E_{a,b}\parenv{\bv}}
 \le\abs{\set{\by\in\cG:\bv\notin S\parenv{\by}}}
 \le 2D\,2^D\varepsilon N$.

 Combining Claim A with the preceding estimate, for every
fixed $0<\varepsilon<1$, there exist $a,b,\bv$ such that $\abs{\cA\setminus E_{a,b}\parenv{\bv}}
 \le \abs{\cA\setminus \cG} + \abs{\cG\setminus E_{a,b}(\bv)} \leq C_{q,D,\varepsilon}n^{D-1}
       +2D\,2^D\varepsilon N$. Since $\abs{E_{a,b}\parenv{\bv}}\le B_{q,D}n^D$,
taking $\varepsilon_0=1/\parenv{4D\,2^D}$ gives $N\le B_{q,D}n^D+
 C_{q,D,\varepsilon_0}n^{D-1}+\frac12N$.
Hence $N\le K_{q,D}n^D$ for some constant $K_{q,D}$.
For any $\eta>0$, choose $0<\varepsilon<1$ such that
$2D\,2^D K_{q,D}\varepsilon<\eta/2$.
Then, for sufficiently large $n$, there exists a mixed ball
$E_{a,b}\parenv{\bv}$ satisfying $\frac{\abs{\cA\setminus E_{a,b}\parenv{\bv}}}{n^D}
 \le\frac{C_{q,D,\varepsilon}}{n}
     +2D\,2^D K_{q,D}\varepsilon
 <\eta$. This proves the lemma.
\end{proof}

\section{Periodic factors in the center}\label{sec:global-reduction}

We now ask what a single word outside the ball tells us about
the center. Two kinds of repetition play different roles.
Long constant or alternating factors reduce the size of a mixed
ball when both insertions and deletions are used. Longer periods
can occur even when the ball has the largest possible leading term.

\begin{lemma}\label{lem:center-repetitions}
Let $a,b\ge1$, $a+b=D$, and $\bw\in\Sig^{n+a-b}$.
If $\abs{E_{a,b}\parenv{\bw}} =(1-o(1)) c_a n^D$, then
\begin{equation}\label{eq:runs}
 \abs{\set{i<\abs{\bw}:w_i=w_{i+1}}}=o(n).
\end{equation}
Moreover, every alternating factor $\bw[l:u]$, i.e., period  two, has length $o(n)$.
\end{lemma}

\begin{proof}
Let $r$ be the number of runs in $\bw$.
By~\cite{CK}, we have
\[
 c_a n^D(1-o(1))
 \le\binom{r+a-1}{a}J_b
 =c_a n^D(r/n)^a+O(n^{D-1}).
\]
Hence $r=(1-o(1))n$, therefore $\abs{\set{i<\abs{\bw}:w_i=w_{i+1}}} = n-r = o(n)$, which proves \eqref{eq:runs}.

Suppose $\bw$ contains an alternating factor of linear
length. Write $\bw=\bU\bV$ with
$u=\abs{\bU}\approx n/2$ and $v=\abs{\bV}\approx n/2$.
By symmetry, assume that $\bU$ contains such a linear alternating factor. Let $r_{\bU}$ be the number of runs in $\bU$ and let
$s_1,\ldots,s_l$ be the lengths of its maximal alternating
factors. By the formula in \cite[Eq.~(5)]{BEY}, $\abs{E_{1,1}\parenv{\bU}}
 =r_{\bU}\parenv{(q-1)u-1}+2
 -\sum_{\nu=1}^l\binom{s_\nu-1}{2} \leq (q-1)u^2-\Omega(n^2)$. By distributing the deletions and insertions between
$\bU$ and $\bV$ gives
 \begin{align*}
 \abs{E_{a,b}\parenv{\bw}}
 &\le\sum_{i=0}^a\sum_{j=0}^b
 \abs{E_{i,j}\parenv{\bU}}
 \abs{E_{a-i,b-j}\parenv{\bV}}\\
 &\le\sum_{i=0}^a\sum_{j=0}^b
 \frac{(q-1)^b u^{i+j}v^{D-i-j}}
 {i!j!(a-i)!(b-j)!}-\Omega(n^D)\\
 &=c_a(u+v)^D-\Omega(n^D),
 \end{align*}
where the loss $\Omega(n^D)$ comes from the term $\abs{E_{1,1}\parenv{\bU}}
 \abs{E_{a-1,b-1}\parenv{\bV}}$. This contradicts the hypothesis. Together with \eqref{eq:runs}, this shows that every factor of period one or two has length $o(n)$.
\end{proof}

Put $m=\abs{\bw}$. We shall compare a word outside the ball with
words obtained from $\bw$ by adding or removing whole periods.
Let $\bP=\bw[l:r]$ be a factor of least period $p$.
Write $\bP=\bU^k\bV,~
 \bU=\bP[1:p],~
 k=\floor{\abs{\bP}/p},$ where $\bV$ is a proper prefix of $\bU$, possibly empty.
For every integer $\tau\ge-k$, define $\bw^{\parenv{\tau}}
 =\bw[1:l-1]\bU^{k+\tau}\bV\bw[r+1:m]$.

\begin{lemma}\label{lem:global-reduction}
Let $\cA\subseteq\Sig^n$ be an anticode of diameter
at most $D$, and let $E=E_{a,b}\parenv{\bw}$, where
$a+b=D$, $b\ge1$ and $(q,a)\ne(2,0)$.
Suppose that $\abs{E}=(1-o(1)) c_a n^D,~
 \abs{E\setminus\cA}=o(n^D),~
 \cA\setminus E\ne\emptyset$.
Then $q\ge3$ and the following hold.
\begin{enumerate}
 \item Every substring of $\bw$ of length $\Omega(n)$
 contains a substring of length $\Omega(n)$
 and least period at most $5D$.

 \item Let $\bP$ be any substring of $\bw$ of length
 $\Omega(n)$ and least period $p\le5D$.
 Then $p\ge3$, and for every $\bz\in\cA\setminus E$,
 there exists a nonzero integer $\tau$ satisfying
 \begin{equation}\label{eq:common-containment}
  \ed\parenv{\bw^{\parenv{\tau}},\bz}
  \le D-(p-2)\abs{\tau},
  \text{ with } -a\le(p-1)\tau\le b.
 \end{equation}
 Moreover, if $\bP$ not use all letters from $\Sig$, then $\tau$
 is negative.
\end{enumerate}
\end{lemma}

\begin{proof}
Let $m=n+a-b$. 
Fix $\bz\in\cA\setminus E$ and an interval $[L,R]\subseteq[1,m]$
of length $\Omega(n)$ from $\bw$. Since $\abs{E\cap\cA}=(1-o(1)) c_a n^D$,
we may take $\by_0\in E\cap\cA$. Then $D<\ed\parenv{\bw,\bz} \le\ed\parenv{\bw,\by_0}+\ed\parenv{\by_0,\bz}\le3D$.

In an longest common subsequence of $\bw$ and $\bz$, at most $3D$ missed positions split $[L,R]$ into at most $3D+1$ consecutive intervals. Removing $5D$ positions from each end of a longest one leaves
an interval $[g,h]$ of length $\Omega(n)$ with
\begin{equation}\label{eq:common-copy}
 [g-5D,h+5D]\subseteq[L,R],\text{ and }
 w_j=z_{j+c}\text{ for }g-5D\le j\le h+5D,\text{ with some } \abs{c}\le3D.
\end{equation}

Partition $[g,h]$ into $2D+1$ successive intervals $G_0,B_1,G_1,\ldots,B_D,G_D$
whose lengths differ by at most one.
We construct $\by\in E_{a,b}\parenv{\bw}$ by keeping
all letters inside $G_0,\ldots,G_D$ unchanged and
making one edit in each $B_i$. For each $B_i=[L_i,R_i]$, choose
$x_i\in[L_i,R_i-1]$ and replace $\bw[L_i:R_i]$ by $\bw[L_i:x_i-1]\bw[x_i+1:R_i]$ for $1\le i\le a$ and $\bw[L_i:x_i-1]c_i\bw[x_i:R_i]$ for $a<i\le D$, where $w_{x_i}\ne w_{x_i+1}$ for $i\le a$
and $c_i\ne w_{x_i}$ for $i>a$.
If there exists a letter
$c^*\in\Sig\setminus\set{w_L,\ldots,w_R}$,
take $c_{a+1}=\cdots=c_D=c^*$. Each $x_i$ has $\Omega(n)$ choices, by \eqref{eq:runs} for $1\leq i \leq a$. Every distinct $x_i$ for $i\in [D]$ will produces distinct words, we then have $\Omega(n^D)$
distinct words in $E$. Since $\abs{E\setminus\cA}=o(n^D)$, we can  choose one such word $\by\in\cA$.

On each $G_i$, we compare the shift in \eqref{eq:common-copy}
with the shift obtained by matching $\bw$ to $\bz$ through $\by$. For each $0\le i\le D$, let $s_i$ be the number of
insertions minus deletions preceding $G_i$. Thus
\[
 s_i=
 \begin{cases}
 -i,&0\le i\le a,\\
 i-2a,&a<i\le D.
 \end{cases}
\]
Since no edit occurs in $G_i$, we have $w_j=y_{j+s_i}$ for $j\in G_i$. Fix a longest common subsequence of $\by$ and $\bz$.
Since $\LCS\parenv{\by,\bz}\ge n-D$, the same argument
as in \eqref{eq:common-copy} gives an interval
$K_i\subseteq G_i$ with $\abs{K_i}\ge\frac{\abs{G_i}-D}{2D+1}=\Omega(n)$
and an integer $f_i$ with $\abs{f_i}\le D$ such that $y_{j+s_i}=z_{j+s_i+f_i}$ for all $j\in K_i$. Put $d_i=s_i+f_i-c$. Since $\abs{d_i}\le\abs{s_i}+\abs{f_i}+\abs{c}\le5D$, we have $j+d_i\in[g-5D,h+5D]$ for every $j\in K_i$.
Consequently, by \eqref{eq:common-copy}, we have $w_j=y_{j+s_i}
    =z_{j+s_i+f_i}
    =z_{j+c+d_i}
    =w_{j+d_i}$ for all $j\in K_i$.

    Put $u_i=\min K_i$, $r_i=u_i+s_i$ and $v_i=u_i+c+d_i$ for $0\le i\le D$. Let $e_i=\ed\parenv{
 \by[r_{i-1}+1:r_i],\bz[v_{i-1}+1:v_i]}$.
Since the edit distance is at least the absolute difference
in lengths, we have $e_i
 \ge\abs{\parenv{r_i-r_{i-1}}-\parenv{v_i-v_{i-1}}}=\abs{\parenv{s_i-s_{i-1}}-\parenv{d_i-d_{i-1}}}.$ All $D$ edits transforming $\bw$ into $\by$ occur
in $\bw[u_0+1:u_D]$. Since $r_0=u_0$ and $r_D=u_D+b-a$, we obtain $\by[1:r_0]=\bw[1:u_0]$ and $\by[r_D+1:n]=\bw[u_D+1:m]$.
Let $y_{r_i}=z_{v_i}$ be the $k_i$-th letter of the
chosen longest common subsequence. By the maximality of its length, $\LCS\parenv{
 \by[r_{i-1}+1:r_i],\bz[v_{i-1}+1:v_i]}
 =k_i-k_{i-1}$. Thus, setting $e=\sum_{i=1}^D e_i$, we have
\[
 \begin{aligned}
 2D\ge\ed\parenv{\by,\bz}
 &=\ed\parenv{\by[1:r_0],\bz[1:v_0]}+e +\ed\parenv{\by[r_D+1:n],\bz[v_D+1:n]}\\
 &=\ed\parenv{\bw[1:u_0],\bz[1:v_0]}+e+\ed\parenv{\bw[u_D+1:m],\bz[v_D+1:n]}.
 \end{aligned}
\]

Replacing $\by[r_0+1:r_D]$ by $\bz[v_0+1:v_D]$ gives $\bw'\eqdef\bw[1:u_0]\,\bz[v_0+1:v_D]\,\bw[u_D+1:m]$ and $\ed\parenv{\bw',\bz}
 \le\ed\parenv{\by,\bz}-e\le2D-e$. By \eqref{eq:common-copy}, $\bz[v_0+1:v_D]=\bw[u_0+d_0+1:u_D+d_D]$. Suppose $d_i=0$ for all $0\le i\le D$.
Then $\bw'=\bw$ and $e\ge\sum_{i=1}^D\abs{s_i-s_{i-1}}=D$.
It follows that
$\ed\parenv{\bw,\bz}\le D$, contradicting $\bz\notin E$. Thus $d_i\ne0$ for some $i$.
Since $w_j=w_{j+d_i}$ for all $j\in K_i$ and
$\abs{K_i}=\Omega(n)$, and the interval $[\min K_i+\min\set{0,d_i},
   \max K_i+\max\set{0,d_i}]
 \subseteq[L,R]$
defines a factor of length $\Omega(n)$ and period
$\abs{d_i}\le5D$. This proves~(i).

For part~(ii), repeat the construction with $[L,R]=[l,r]$,
where $\bP=\bw[l:r]$ has length $\Omega\parenv{n}$
and least period $p\le5D$.
If $\bP$ omits a letter, let $\alpha=c^*$ be the letter
chosen above. Then $y_{x_i+s_{i-1}}=\alpha$ for all $a<i\le D$.
Suppose $y_{x_i+s_{i-1}}$ and $z_j$ are corresponding
letters in the chosen longest common subsequence. Then
\[
 \begin{aligned}
 \abs{j-c-x_i}
 &\le\abs{j-\parenv{x_i+s_{i-1}}}
      +\abs{s_{i-1}}+\abs{c}\\
 &\le D+D+3D=5D.
 \end{aligned}
\]
Since $x_i\in[g,h]$, we have $j-c\in[g-5D,h+5D]\subseteq[l,r]$.
By \eqref{eq:common-copy}, we have $\alpha=y_{x_i+s_{i-1}}=z_j=w_{j-c}
 \in\set{w_l,\ldots,w_r}$,
a contradiction. Thus none of the $b$ inserted letters
is used in the chosen longest common subsequence. If $a=0$, then $\bw\preceq\bz$, a contradiction. Thus for $a=0$,
$\bP$ contains every letter and $p\ge q\ge3$.

If $a>0$, Lemma~3.1 gives $p\ge3$.
If $w_j=w_{j+1}$ for some $l\le j<r$, then $\abs{\set{i<m:w_i=w_{i+1}}}
 \ge\floor*{\frac{\abs{\bP}-1}{p}}
 =\Omega\parenv{n}$,
contradicting \eqref{eq:runs}.
Thus consecutive letters of $\bP$ are distinct.
If $q=2$, then $\bP$ has period two, contradicting $p\ge3$. Thus $q\geq 3$. Since $\abs{K_i}\ge p$ and
$w_j=w_{j+d_i}$ for all $j\in K_i$,
the word $\bU$ is invariant under a cyclic shift by $d_i$.
Hence $\gcd\parenv{p,d_i}$ is a period of $\bP$.
By the minimality of $p$, we have $d_i=pt_i$ for $ 0\le i\le D$ and $t_i\in\mathbb Z$. Define $\tau=t_D-t_0$.
By~\eqref{eq:common-copy},
$\bw'$ is obtained from $\bw$ by replacing $\bw[u_0+1:u_D]
 \text{ with }
 \bw[u_0+pt_0+1:u_D+pt_D]$.
Both substrings lie in $\bP$ and start at congruent
positions modulo $p$. Their lengths differ by $p\parenv{t_D-t_0}=p\tau$.
By periodicity, this replacement changes
$\bP=\bU^k\bV$ into $\bU^{k+\tau}\bV$.
Hence $\bw'=\bw^{\parenv{\tau}}$.

Since $\abs{s_i-s_{i-1}}=1$, for every integer $t$ we have $\abs{pt-(s_i-s_{i-1})}\ge 1+(p-2)\abs{t}$.
Taking $t=t_i-t_{i-1}$ and summing gives $e\ge D+(p-2)\sum_{i=1}^D\abs{t_i-t_{i-1}}
 \ge D+(p-2)\abs{\tau}.$ Thus
\[
 \abs{a-b+p\tau}\le\ed\parenv{\bw^{\parenv{\tau}},\bz}
 \le D-(p-2)\abs{\tau}.
\]
Since $\bz\notin E$, we have $\tau\ne0$.
Using $D=a+b$ gives $-a\le(p-1)\tau\le b$.

Finally, suppose $\bP$ omits a letter and $\tau\ge0$.
By periodicity, $\bw[u_0+1:u_D]=\bz[v_0+1:v_0+u_D-u_0]$.
Write the chosen longest common subsequence of $\by$ and $\bz$ as $\bc_1\bc_2\bc_3$, where
$\bc_1,\bc_2,\bc_3$ correspond to
$\by[1:r_0]$, $\by[r_0+1:r_D]$ and
$\by[r_D+1:n]$, respectively.
Since none of the $b$ inserted letters is used, $\abs{\bc_2}\le r_D-r_0-b=u_D-u_0-a$.
Thus $\bc_1\,\bw[u_0+1:u_D]\,\bc_3$
is a common subsequence of $\bw$ and $\bz$. Hence $\LCS\parenv{\bw,\bz}
 \ge\abs{\bc_1}+u_D-u_0+\abs{\bc_3}\ge\LCS\parenv{\by,\bz}+a\ge n-D+a=n-b,$
contradicting $\bz\notin E$. Hence $\tau<0$.
\end{proof}

\section{Binary case: $q=2$}\label{sec:binary-one}

The conclusion $q\ge3$ of Lemma~\ref{lem:global-reduction} settles
the case $D\ge2$. Diameter one requires a separate argument.

\begin{theorem}\label{thm:binary}
For $q=2$ and fixed $D\ge2$, every maximum anticode
of diameter at most $D$ is a largest mixed ball
for all sufficiently large $n$.
\end{theorem}

\begin{proof}
Let $\cA$ be a maximum anticode and let
$E=E_{a,b}\parenv{\bw}$ be the mixed ball chosen above. Since $\floor{(D+1)/q} \geq 1$, we have $a,b\ge1$. By Lemma~\ref{lem:near}, $\abs{E\setminus \cA} \leq \abs{\cA \setminus E} =o(n^D)$.
If $\cA\setminus E\ne\emptyset$,
then Lemma~\ref{lem:global-reduction} gives $q\ge3$,
a contradiction. Thus $\cA\setminus E=\emptyset$, we have $\cA=E$ and $\abs{E}=B_2\parenv{n,D}$.
\end{proof}

For $D=1$ the maximum size $n+1$ is known
\cite[Theorem~1]{CCK}. We describe all families attaining it.
The recursion deletes the last coordinate and records the prefixes
that admit both extensions.

Let $m\ge1$ and let $\cF\subseteq\Sigma_2^m$ be a maximum family of
diameter one. For $\bu\in\cF$, put $a=u_m$, $b=1-a$ and
\[
 \cF_b=\cF\cap D_1\parenv{\bu a},\qquad
 \cF_a=\parenv{\cF\setminus\cF_b}\cup\set{\bu}.
\]
Append $a$ to each word in $\cF_a$ and $b$ to each word in $\cF_b$
to obtain
\[
 \cA\parenv{\cF,\bu}
 =\set{\bv a:\bv\in\cF_a}\cup\set{\bv b:\bv\in\cF_b}.
\]

\begin{theorem}\label{thm:binary-one}
With the notation above, the following statements hold.
\begin{enumerate}
\item
$\cA\parenv{\cF,\bu}$ is a maximum anticode of diameter one
in $\Sigma_2^{m+1}$ if and only if
\begin{equation}\label{eq:binary-extension}
 \bv\preceq\bw b
 \quad\text{or}\quad
 \bw\preceq\bv a
 \qquad
 \text{for all }\bv\in \cF_a,\ \bw\in \cF_b.
\end{equation}

\item
Every maximum anticode $\cA\subseteq\Sigma_2^{m+1}$
of diameter one has a unique representation
$\cA=\cA\parenv{\cF,\bu}$, where $\cF\subseteq\Sigma_2^m$
is a maximum anticode of diameter one and $\bu\in \cF$.

\item
For every $n\ge4$, let $\bP$ be the suffix of
$\parenv{01}^n$ of length $n-3$. Then
\[
 \cA^*=\set{\bu10:\bu\in I_1\parenv{\bP}}
 \cup\set{\bP101,\bP011}
\]
is a maximum anticode of diameter one contained in
no mixed ball $E_{a,b}\parenv{\bw}$ with $a+b=1$.
\end{enumerate}
\end{theorem}

\begin{proof}
It is easy to observe that for any $\bv,\bw\in\Sigma_2^m$
and distinct $c,d\in\Sigma_2$,
\begin{equation}\label{eq:last-d1}
 d_F\parenv{\bv c,\bw d}\le1
 \quad\Longleftrightarrow\quad
 \bv\preceq\bw d
 \quad\text{or}\quad
 \bw\preceq\bv c.
\end{equation}

(i) Since $\bu\in \cF_b$, we have $\cF_a\cup \cF_b=\cF$ and $
 \cF_a\cap \cF_b=\set{\bu}$.
Consequently, $\abs{\cA\parenv{\cF,\bu}}
 =\abs{\cF_a}+\abs{\cF_b}
 =\abs{\cF}+1=m+2$.
For each $c\in\set{a,b}$ and $\bv,\bw\in \cF_c$, we have $d_F\parenv{\bv c,\bw c}
 =d_F\parenv{\bv,\bw}\le1$.
Thus $\cA\parenv{\cF,\bu}$ has diameter one if and only if $d_F\parenv{\bv a,\bw b}\le1$ for all $\bv\in \cF_a,\ \bw\in \cF_b$.

(ii) Let $\cA\subseteq\Sigma_2^{m+1}$ be an anticode of diameter at most one. Define $\cF=\set{\by[1:m]:\by\in\cA},$ $\cU=\set{\bu\in\cF:\bu0,\bu1\in\cA}$. For any $\bv c,\bw d\in\cA$, $\LCS\parenv{\bv,\bw}
 \ge\LCS\parenv{\bv c,\bw d}-1
 \ge m-1$. Hence $\cF$ has diameter at most one. We claim that $\abs{\cU}\le1$.
Suppose $\bu,\bv\in \cU$ are distinct. Without loss of generality, the last run of $\bu$ is
at least as long as that of $\bv$.
Let $r$ be its length and put $a=u_m$, $b=1-a$.
Since $\bu a,\bv b\in\cA$ and $\bu\npreceq\bv b$,
\eqref{eq:last-d1} gives $\bv\preceq\bu a$.
Since $\bv\ne\bu$, the deleted position in $\bu a$
must lie outside its last run. Thus $\bv$ ends in
$a^{r+1}$, contradicting the choice of $\bu$.

Now suppose $\cA$ is maximum. Then $m+2=\abs{\cA}
 =\abs{\cF}+\abs{\cU}
 \le\parenv{m+1}+1$.
Hence $\abs{\cF}=m+1$ and $\cU=\set{\bu}$ for some $\bu\in \cF$. It remains to determine which words in $\cF$ are extended
by $a=u_m$ and which by $b=1-a$.
We show that $\bv b\in\cA
 $ if and only if $
 \bv\in D_1\parenv{\bu a}$ for $\bv\in \cF$.

The assertion is immediate for $\bv=\bu$.
Fix $\bv\in \cF\setminus\set{\bu}$.
Since $u_m\ne b$, we have $\bu\npreceq\bv b$.
By \eqref{eq:last-d1} and \eqref{eq:cancel}, $d_F\parenv{\bv b,\bu a}\le1$ if and only if $\bv\preceq\bu a$, and $d_F\parenv{\bv b,\bu b}=d_F\parenv{\bv,\bu}\le1$.
Thus $\bv b\in\cA$ implies $\bv\preceq\bu a$. Conversely, suppose $\bv\preceq\bu a$.
If $\bv a\in\cA$, then the preceding two relations imply
that $\set{\bu a,\bu b,\bv a,\bv b}$
is an anticode of diameter one. This contradicts $\abs{\cU}\le1$ applied to this four-word family.
Hence $\bv b\in\cA$. Then it follows that
\[
 \begin{aligned}
 \set{\bv\in \cF:\bv b\in\cA}
 &=\cF\cap D_1\parenv{\bu a}=\cF_b,\\
 \set{\bv\in \cF:\bv a\in\cA}
 &=\parenv{\cF\setminus \cF_b}\cup\set{\bu}=\cF_a.
 \end{aligned}
\]
Therefore $\cA=\cA\parenv{\cF,\bu}$.
The uniqueness of $\cF$ and $\bu$ follows from their
definitions.

(iii) In the end, we provide a non-mixed ball extremal anticode. The alternating word $\bP$ implies $I_1\parenv{\bP}=D_1\parenv{\bP01}$. The three suffixes $10,01,11$ are distinct, so $\abs{\cA^*}=\abs{I_1\parenv{\bP}}+2=n+1$.
All members of $\cA^*\setminus\set{\bP011}$ contain
$\bP10$ as a subsequence.
For every $\bu\in I_1\parenv{\bP}=D_1\parenv{\bP01}$,
the words $\bu10$ and $\bP011$ share the subsequence
$\bu1$ of length $n-1$.
Moreover, $\bP101$ and $\bP011$ share the subsequence
$\bP01$ of length $n-1$.
Thus $\cA^*$ is a maximum anticode of diameter one. Besides, every single-insertion or single-deletion ball contains
at most one word whose last bit differs from that of
its center. However, $\min_{c\in\Sigma_2}
 \abs{\set{\by\in\cA^*:y_n=c}}
 =\min\set{n-1,2}=2$ shows that no mixed ball with $a+b=1$ contains $\cA^*$.
\end{proof}

Starting with $\cF=\set{0,1}$, Theorem~\ref{thm:binary-one}(i)
and (ii) recursively determine all maximum binary families
of diameter one. This proves Theorem~\ref{thm:main} for
$\parenv{q,D}=\parenv{2,1}$. Together with Theorem~\ref{thm:binary},
this settles the binary case.
Throughout the remainder of the paper, we assume that $q\ge3$.

\section{Large alphabets: $q\geq D+1$}\label{sec:large-alphabet}

Suppose that $q\ge D+1$. We know that the approximating ball
from Lemma~\ref{lem:near} must be an insertion ball. If an extremal
family has any words outside this ball, they all come from a single
word of length $n+1$.

\begin{theorem}\label{thm:large-alphabet}
Let $q\ge D+1$ and let $n$ be sufficiently large.
Then the following statements hold.
\begin{enumerate}
\item If $q\ge D+2$, then $A_q\parenv{n,D}=J_D$.
The maximum anticodes are precisely the $q^{n-D}$ distinct
insertion balls $I_D\parenv{\bw}$, $\bw\in\Sig^{n-D}$.

\item If $q=D+1$, let $\cA$ be a maximum anticode and
take $E=E_{a,b}\parenv{\bw}$ as in \eqref{eq:common-count}.
Then $E=I_D\parenv{\bw}$. Moreover, if $\cA\ne E$,
then $\bw$ contains a factor $\bP$ of linear length
and least period $q$, whose period is a permutation of $\Sig$,
such that $\cA\setminus E\subseteq D_1\parenv{\bw^{\parenv{1}}}$.
\end{enumerate}
\end{theorem}

\begin{proof}
Let $\cA$ be a maximum anticode and take
$E=E_{a,b}\parenv{\bw}$ as in \eqref{eq:common-count}.
Put $X=\cA\setminus E$.
By the preceding bounds, $a\le1$ and only insertion balls
attain $B_q\parenv{n,D}=J_D$.
If $X=\emptyset$, then $\cA=E=I_D\parenv{\bw}$ by maximality.

Suppose $X\ne\emptyset$ along $n$
tending to infinity.
By Lemma~\ref{lem:global-reduction}, take a factor $\bP$
of linear length and least period $3\le p\le5D$ in $\bw$.
For each $\bz\in X$, the integer $\tau\ne0$
in \eqref{eq:common-containment} satisfies $-1\le-a\le(p-1)\tau\le b$.
Since $p\ge3$, we have $\tau>0$.
By the last assertion of Lemma~\ref{lem:global-reduction},
$\bP$ contains every letter of $\Sig$. Hence $D\le q-1\le p-1\le(p-1)\tau\le b\le D$.
Consequently,
\[
 p=q=D+1,\qquad \tau=1,\qquad (a,b)=(0,D).
\]
Thus each period of $\bP$ is a permutation of $\Sig$.
Moreover, \eqref{eq:common-containment} gives $ \abs{\bw^{\parenv{1}}}=n+1,~
 \ed\parenv{\bw^{\parenv{1}},\bz}
 \le D-(q-2)=1,$
and hence $\bz\in D_1\parenv{\bw^{\parenv{1}}}$.
This proves~(ii).

For $q\ge D+2$, we necessarily have $X=\emptyset$.
Thus every maximum anticode is an insertion ball of size $J_D$.
Hence there are exactly $q^{n-D}$ maximum anticodes by choosing distinct center $\bw\in\Sig^{n-D}$.
\end{proof}

By Theorem~\ref{thm:large-alphabet}, it remains to consider
$q=D+1$ and $\cA\ne E=I_D\parenv{\bw}$.
Put $X=\cA\setminus E\subseteq D_1\parenv{\bw^{\parenv{1}}}$ and $H=E\setminus\cA$.

We shall match each word of $X$ with a distinct word of $H$.
The point is to choose the latter word so that it cannot belong to
any family of diameter at most $D$ containing the former.

Extend $\bP$ maximally with period $q$ and write $\bw=\bL\bP\bR$ and $\bw^{\parenv{1}}=\bL\bP\bC\bR=\bL\bC_\ell\bP\bR$,
where $\bC$ and $\bC_\ell$ are the next and preceding periods of
$\bP$, both permutations of $\Sig$. By \eqref{eq:common-containment}, $\abs{\bw^{\parenv{1}}}=n+1,~\ed\parenv{\bw^{\parenv{1}},\bz}\le1\text{ for all } \bz\in X$. Hence every $\bz\in X$ comes from a deletion in $\bL$ or $\bR$ since deleting any single letter of $\bP\bC$ still allows $\bz \in I_D(\bw)$.
After reversal and relabeling, assume that at least one deletion
is in $\bR$ and that $\bC=01\cdots D$. We assign to each $\bz\in X$
a distinct word of $H$.

\begin{lemma}\label{lem:tail-injection}
Let $q=D+1\ge3$. For any permutation $\bC$ of $\Sig$ and any word $\bT$, there is
an injection $f:\set{\bv\in D_1\parenv{\bC\bT}:\bT\npreceq\bv}
 \longrightarrow I_D\parenv{\bT}$
satisfying $\LCS\parenv{f\parenv{\bv},\bv}<\abs{\bT}$.
\end{lemma}

\begin{proof}
Since $\bT\npreceq\bv$, the deletion occurs in $\bT$. Define $ \bT=\bA c^hd\bB,~
 \bv=\bC\bA c^{h-1}d\bB$, where $c^h$ is the run containing the deletion. If this is the last run, let both $d$ and $\bB$ be empty.
Otherwise, let $d$ be the next letter, so $d\ne c$.
By \eqref{eq:cancel}, $\bA c\npreceq\bC\bA$.
Thus $k=\abs{\bA}\ge1$ and $A_k\ne c$. Let $\bW$ be the suffix of $\bC\bA$ of length $q+1$. Choose
\[
 s=\begin{cases}
 c, &\text{if } cc\npreceq\bW,\\
 \min\set{x\in\Sig:x\npreceq\bW},
    &\text{if } cc\preceq\bW\text{ and }\bW\text{ omits a letter},\\
 A_k, &\text{if } cc\preceq\bW\text{ and }\bW\text{ contains every letter}.
 \end{cases}
\]
In the last case, since $\abs{\bW}=q+1$, only $c$ repeats
in $\bW$. Thus the letter $A_k\ne c$ only occurs at the end
of $\bW$. Consequently, by the definition of $s$, we have for every $x\in\set{c,s}$, $\bA x\npreceq\bC\bA$ and $sx\npreceq\bW$.
We now define the function
\[
 f\parenv{\bv}=
 \begin{cases}
 \bA c^{h+D-1}dc\bB,
    &\text{if }s=c,\\
 \bA s^Dc^hd\bB,&\text{otherwise}.
 \end{cases}
\]
Clearly, $f\parenv{\bv}\in I_D\parenv{\bT}$. We first verify the LCS bound.
Every common subsequence of $\bA s^Dc$ and $\bC \bA$ of length $k+1$
either equals $\bA x$ or ends in $sx$ for some
$x\in\set{c,s}\preceq \bW$. Then we have $\LCS(\bA s^Dc, \bC\bA) \leq k$. Hence
\[
 \begin{aligned}
 \LCS\parenv{\bA s^Dc^hd\bB,\bv}
 &=\LCS\parenv{\bA s^Dc,\bC\bA}+h-1+\abs{d\bB}\\
 &\le k+h-1+\abs{d\bB}=\abs{\bT}-1.
 \end{aligned}
\]
In the first case, cancel the common suffix $\bB$ and put
$\bu=\bA c^{h+D-1}$ and $\bw=\bC\bA c^{h-1}$.
Since $c\ne d$, the LCS recurrence gives
\[
 \begin{aligned}
 \LCS\parenv{\bu dc,\bw d}
 &=\max\set{\LCS\parenv{\bu dc,\bw},
             1+\LCS\parenv{\bu,\bw}}\\
 &\le 1+\LCS\parenv{\bu c,\bw}\\
 &=\LCS\parenv{\bu cd,\bw d}.
 \end{aligned}
\]
Hence, in both cases, $ \LCS\parenv{f\parenv{\bv},\bv} \leq \LCS\parenv{\bA s^Dc^hd\bB,\bv}<\abs{\bT}$.

To prove injectivity, let $\bv\ne\bv'$ correspond to
deletions in two distinct runs of $\bT$.
Without loss of generality, suppose that the deletions for $\bv$ and $\bv'$ occur in $c^h$
and $d\bB$, respectively. Let $\ell\parenv{\bY}$ denote the number of consecutive
copies of $c$ immediately following $\bA$ in $\bY$.
By construction, $\ell\parenv{f\parenv{\bv}}\in\set{0,h+D-1}$ and $\ell\parenv{f\parenv{\bv'}}\in\set{h,h+D}$, since the only way to extend $c^h$ in $f\parenv{\bv'}$
is to insert $c^D$ immediately before $d$.
As $D\ge2$, the two sets are disjoint.
Hence $f\parenv{\bv}\ne f\parenv{\bv'}$.
\end{proof}

\begin{theorem}\label{thm:critical}
Let $q=D+1\ge3$. For all sufficiently large $n$,
\[
 A_q\parenv{n,D}=J_D=\sum_{i=0}^D\binom{n}{i}D^i.
\]
\end{theorem}

\begin{proof}
Let $\cA$ be a maximum anticode.
By Theorem~\ref{thm:large-alphabet}, take
$E=I_D\parenv{\bw}$, $X=\cA\setminus E,$ and $H=E\setminus\cA$.
Since $\abs{\cA}\ge\abs{E}=J_D$, we have
$\abs{H}\le\abs{X}$. To obtain $\abs{\cA} = \abs{E} +\abs{X} - \abs{H}=\abs{E}$, it suffices to construct an injection $F:X\to H$.

Suppose $X\ne\emptyset$.
By Theorem~\ref{thm:large-alphabet}, we have
$X\subseteq D_1\parenv{\bw^{\parenv{1}}}$.
Extend $\bP$ maximally with period $q$ and write $\bw=\bL\bP\bR,~
 \bw^{\parenv{1}}
 =\bL\bP\bC\bR
 =\bL\bC_\ell\bP\bR,$
where $\bC$ and $\bC_\ell$ are permutations of $\Sig$.
Then every $\bz\in X$ arises from a deletion in either $\bL$ or $\bR$. For a deletion in $\bR$, write
$\bz=\bL\bP\bv$, where $\bv\in D_1\parenv{\bC\bR}$ and $\bR\npreceq\bv$. By Lemma~\ref{lem:tail-injection} and \eqref{eq:cancel},
the function $F\parenv{\bz}=\bL\bP f\parenv{\bv}\in H$
is injective. For a deletion in $\bL$, apply the same construction
to the reversed words and reverse the output. The two images are disjoint, since their $\bP$ starts at
positions $\abs{\bL}+1$ and $\abs{\bL}+D+1$,
respectively, whereas $P_1\ne P_{D+1}$.
Hence $F$ is injective. 
Therefore, $A_q\parenv{n,D}=J_D$.
\end{proof}

The injection allows equality with $X$ and $H$ both nonempty.
In the following construction each consists of one word.

\begin{corollary}\label{cor:critical-example}
Let $q=D+1\ge3$. For all sufficiently large $n$,
there exists a maximum anticode of diameter $D$
that is not contained in any mixed ball with $a+b=D$.
\end{corollary}

\begin{proof}
Let $\bC=01\cdots D$ and let $\bP$ be the suffix of
$\bC^n$ of length $n-D-2$. Set
\[
 \bw=\bP10,~
 \be=\bP1\,0^{D+1},~
 \bz=\bP\bC1.
\]
Consider $\cA=\parenv{I_D\parenv{\bw}\setminus\set{\be}}
      \cup\set{\bz}$.
Since $10\npreceq\bC1$, we have $\bw\npreceq\bz$
by \eqref{eq:cancel}. Thus $\abs{\cA}=J_D$. Clear $\cA$ is not a mixed ball. Suppose $\cA\subseteq I_D\parenv{\bv}$ for some
$\bv\in\Sig^{n-D}$.
Choose $s\in\Sig\setminus\set{v_1,e_1}$.
Then $s^D\bw\in\cA$ implies $\bv\preceq s^D\bw$. Therefore $\bv=\bw$, which is a contradiction.

It suffices to show that $\LCS\parenv{\by,\bz}\ge n-D$
for every $\by\in\cA\setminus\set{\bz}$.
Since any $q$ consecutive letters of $\bP\bC$ form a
permutation of $\Sig$ and deleting them leaves $\bP$,
we have $\bu\preceq\bP\bC$ for every $\bu\in I_1\parenv{\bP}$.
Thus, if $\bu1\preceq\by$, then $\bu1$ is a common
subsequence of $\by$ and $\bz$.
Similarly, if $\bP1s\preceq\by$ for some $s\ne0$,
then $\bP1s$ is a common subsequence of $\by$ and $\bz$,
since $1s\preceq\bC1$.
Excluding both cases yields
$\by=\bP1\,0^{D+1}=\be$, a contradiction.
Therefore, $\cA$ is an anticode of diameter at most $D$
and is maximum by Theorem~\ref{thm:critical}.
\end{proof}

\section{Small alphabets: $3\leq q \leq D$}\label{sec:small}

Suppose that $3\le q\le D$. Here a bound on the number of words
outside the ball must be compared with the number of words lost
through repeated representations. We first give the upper bound. For fixed $j\ge0$, set
$F_j\parenv{\bu}=\set{\bz\in\Sig^n:\ed\parenv{\bu,\bz}\le j}$.
For a specified periodic factor $\bP$, the subscript in
$\bw_{\bP}^{\parenv{\tau}}$ indicates where we add or remove
periods, as in Section~\ref{sec:global-reduction}.

Let $\cA,E=E_{a,b}\parenv{\bw},X,H$ be as in \eqref{eq:common-count}
and let $m=\abs{\bw}=n+a-b$. Since $c_a=c_{q,D}\ge c_1>c_0$, we have $a\ge1$. Moreover, $\frac{c_a}{c_{a-1}}=\frac{b+1}{a\parenv{q-1}}\ge1$ implies $ b+1\ge\parenv{q-1}a$. Thus $ b\ge\max\set{a,q-2}$. Suppose $X\ne\emptyset$ for large $n$. By \eqref{eq:common-count}, $\abs{H}\le\abs{X}=o\parenv{n^D}$.
Lemma~\ref{lem:global-reduction} gives a factor $\bP$ of length
$\ell=\Omega\parenv{n}$ and least period $3\le p\le5D$ in every
interval of linear length. For any such $\bP$, define $\bw_{\bP}^{\pm}=\bw^{\parenv{\pm1}}$ obtained by increasing or decreasing one period of $\bP$, $d=b-p+1$ and $k=D-p+2=a+1+d$.
\begin{subequations}\label{eq:small-cover}
By \eqref{eq:common-containment}, we have
\begin{equation}\label{eq:small-containment}
 X\subseteq
 \bigcup_{\substack{\tau\in\Z\setminus\set{0}\\
                     -a\le\parenv{p-1}\tau\le b}}
 F_{D-\parenv{p-2}\abs{\tau}}
 \parenv*{\bw_{\bP}^{\parenv{\tau}}}.
\end{equation}
Since $a\le b$ and $X\ne\emptyset$, we have $p-1\le\parenv{p-1}\abs{\tau}\le b$, and $p\le b+1$. Then $d\ge0$.
Counting edit positions gives $\abs{F_j\parenv{\bu}}=O\parenv{n^j}$.
In \eqref{eq:common-containment} the edit distance is $k$ for $\abs{\tau}=1$
and at most $k-1$ for $\abs{\tau}\ge2$. Since $\abs{\tau}\le D$, we have
\begin{equation}\label{eq:small-remainder}
 \abs*{X\setminus\parenv*{F_k\parenv{\bw_{\bP}^+}
             \cup F_k\parenv{\bw_{\bP}^-}}}=O\parenv{n^{k-1}},
 \text{ and } \abs{X}=O\parenv{n^k}.
\end{equation}
\end{subequations}

Two estimates will be used. The first shows that balls with
distinct centers have small intersection if one center has no
long factor of period one or two. The second gives a lower bound
on $\abs{X}$ of the same order as the upper bound in
\eqref{eq:small-remainder}. We defer its proof to
Section~\ref{sec:volume-comparison}.

\begin{lemma}\label{lem:small-intersection}
Let $\bU\ne\bV$ have lengths $n+O\parenv{1}$. If the longest
factor of $\bU$ of period one or two has length $h=o\parenv{n}$,
then for each fixed $j\ge1$,
\begin{equation}\label{eq:two-centers}
 \abs{F_j\parenv{\bU}\cap F_j\parenv{\bV}}=o\parenv{n^j}.
\end{equation}
\end{lemma}

\begin{proof}
Let $\bW$ be the longest common prefix of $\bU,\bV$ and put
$s=\abs{\bW}+1$. For each $\by\in F_j\parenv{\bU}\cap
F_j\parenv{\bV}$, fix two shortest edit sequences from $\bU$
and $\bV$ to $\by$, respectively, copying equal current
letters by \eqref{eq:cancel}. We claim that the edit positions $x_1,\ldots,x_r$ of at least
one sequence satisfy $r\le j$, and $\abs{x_u-x_v}\le h+2
 \text{ for some }0\le u<v\le r,\text{ where }x_0\eqdef s$.

Compare the two sequences until their first different
operations or until reaching source position $s$, whichever
comes first. Let $(i,t)$ be the current source and output
positions. If $i=s$, at least one sequence must perform an edit at $s$ by the maximality of $\bW$, which proves the claim. If $i<s$, then $U_i=V_i=W_i$. Hence the two different
operations must be a deletion and an insertion. Suppose the claim fails. Since $i$ is an edit position in both sequences, we have $s-i>h+2,~
 [i,i+h+2]\subseteq[1,s-1].$
Moreover, neither sequence performs another edit
in $[i,i+h+2]$. Hence both operations are followed
by at least $h+1$ consecutive copies. Thus
\[
 \begin{array}{c|c|c}
 \text{Operation}&\text{Next positions}&
 \text{Subsequent copies}\\ \hline
 \text{Delete }W_i &(i+1,t)&
 \by[t:t+h]=\bW[i+1:i+h+1]\\
 \text{Insert }y_t &(i,t+1)&
 \by[t+1:t+h+1]=\bW[i:i+h]
 \end{array}
\]
Consequently, $\bW[i:i+h-1]
 =\by[t+1:t+h]
 =\bW[i+2:i+h+1]$, contradicting the definition of $h$, since
$\bW[i:i+h+1]$ has least period one or two.

For fixed positions $u,v$ from the claim, there are $O\parenv{n^{r-1}}$ choices
for the edit positions other than $x_v$ and at most
$2h+5$ choices for $x_v$. Then $\abs{F_j\parenv{\bU}\cap F_j\parenv{\bV}}
 \le\sum_{r=1}^j O\parenv*{\parenv{h+1}n^{r-1}}
 =o\parenv{n^j}$.
\end{proof}

\begin{lemma}\label{lem:maximum-repetitions}
Suppose that $\cA$ is a maximum anticode, $X\ne\emptyset$, and
$1\le a\le b$ with $b\ge q-2$.
Let $\bP$ be any factor of $\bw$ of length
$\ell=\Omega\parenv{n}$ and least period $3\le p\le5D$. Set $d = b-p+1,~k=a+1+d$.
Then $P_1,\ldots,P_p$ are distinct and $\abs{X} = \Omega(n^k)$. More precisely,
\begin{equation}\label{eq:small-lower}
 \abs{X}\ge
 \frac{a\parenv{q-1}^d}{\parenv{a+1}!\,d!}\ell^k-o\parenv{n^k}.
\end{equation}
\end{lemma}

\begin{theorem}\label{thm:small}
Let $3\le q\le D$ be fixed. For all sufficiently large $n$, $A_q\parenv{n,D}=B_q\parenv{n,D}$.
Every maximum anticode in $\Sig^n$ of diameter at most $D$ is a
largest mixed ball $E_{a,b}\parenv{\bw}$. The center $\bw$ and
the pair $\parenv{a,b}$ are unique.
\end{theorem}

\begin{proof}
By \eqref{eq:small-cover} and Lemma~\ref{lem:maximum-repetitions}, we have $\abs{X}=\Theta\parenv{n^{D-p+2}}$. Thus all factors of linear length and least period at most $5D$
have the same least period $p$. Choose a longest such factor $\bP = \bw[l,r]$ with length $\ell$. We first show that $m-\ell=o\parenv{n}$.

Otherwise, we have $\max\set{l-1,m-r}\ge\frac{m-\ell}{2}
 =\Omega\parenv{n}$.
By Lemma~\ref{lem:global-reduction}, there exists a factor
$\bQ$ disjoint from $\bP$ of linear length and least period $p$. For $\bT\in\set{\bP,\bQ}$, define $X_{\bT}=F_k\parenv{\bw_{\bT}^+} \cup F_k\parenv{\bw_{\bT}^-}$.
By \eqref{eq:small-cover}, we have $ \abs{X_{\bP}\cap X_{\bQ}}
 \ge \abs{X}-\abs{X\setminus X_{\bP}}-\abs{X\setminus X_{\bQ}}=\Omega\parenv{n^k}.$
Hence, there is some $\sigma,\tau\in\set{+,-}$ such that $\abs*{F_k\parenv{\bw_{\bP}^{\sigma}}
       \cap F_k\parenv{\bw_{\bQ}^{\tau}}}=\Omega\parenv{n^k}$. By Lemma~\ref{lem:center-repetitions}, the longest factor
of $\bw$ of period at most two has length $h=o\parenv{n}$.
After adding or removing one period, such a factor has
length at most $2h+p=o\parenv{n}$.
Thus Lemma~\ref{lem:small-intersection} implies $\bw_{\bP}^{\sigma}=\bw_{\bQ}^{\tau}$ and $\sigma=\tau$. Without loss of generality, suppose $\bP$ precedes $\bQ$.
Write $\bw=\bA\bU\bB\bV\bC$, where $\bU$ and $\bV$
are the first $p$ letters of $\bP$ and the last $p$
letters of $\bQ$, respectively. By periodicity,
\[
 \begin{array}{c|cc}
 \sigma & \bw_{\bP}^{\sigma} & \bw_{\bQ}^{\sigma}\\ \hline
 + & \bA\bU\bU\bB\bV\bC & \bA\bU\bB\bV\bV\bC\\
 - & \bA\bB\bV\bC & \bA\bU\bB\bC
 \end{array}
\]
Both cases give $\bU\bB=\bB\bV$.
Since $\abs{\bU}=\abs{\bV}=p$, the factor $\bU\bB\bV$
has period $p$ and length greater than $\ell$,
a contradiction. Hence $\ell=n-o(n)$.

Write $\bw=\bA\bP\bB$ and
$\bw^\pm=\bA\bP^\pm\bB=\bw_{\bP}^\pm$.
Since $k=D-p+2$ and $d=b-p+1$, by the definition, we have $F_k\parenv{\bw^+}=E_{a+1,d}\parenv{\bw^+}$ and $F_k\parenv{\bw^-}=E_{a-p+1,b+1}\parenv{\bw^-}$, where the second set is empty if $a<p-1$. Fix $\bz\in X\cap F_k\parenv{\bw^\pm}$.
We exclude the following two cases: (a) A letter of $\bP^+$ is deleted; (b) A letter $c\in\set{P_1,\ldots,P_p}$ is inserted within $\bP^-$. In the case (a), let $\bC$ be a factor of $\bP^+$
of length $p$ containing the deleted position.
We can write $\bP=\bL\bR$, $\bP^+=\bL\bC\bR$. Deleting the specified letter of $\bC$ is therefore
equivalent to inserting the remaining $p-1$ letters
into $\bP$. Hence $\bz \in\bigcup_{\bT\in D_1(\bP^+)}
E_{a,d}(\bA\bT\bB)\subseteq\bigcup_{\bu\in I_{p-1}(\bw)}
E_{a,d}(\bu)\subseteq E_{a,d+p-1}(\bw)
=E_{a,b}(\bw)$. In the case (b), write $\bP^-=\bL\bR$ so that
$c$ is inserted between $\bL$ and $\bR$.
By periodicity, $\bP=\bL\bC\bR$ for some cyclic shift
$\bC$ of $\bP[1:p]$. Since $c\preceq\bC$, we have $\bL c\bR\in D_{p-1}\parenv{\bP}$.
Hence $\bz\in\bigcup_{\bT\in I_1\parenv{\bP^-}\cap
 D_{p-1}\parenv{\bP}}
 E_{a-p+1,b}\parenv{\bA\bT\bB}\subseteq\bigcup_{\bu\in D_{p-1}\parenv{\bw}}
 E_{a-p+1,b}\parenv{\bu}=E_{a,b}\parenv{\bw}$. Both cases contradict $\bz\notin E=E_{a,b}\parenv{\bw}$.

 Since $\ell = n-o(n)$, the number of words obtained by
performing at least one edit outside $\bP^\pm$ or at
its endpoints is at most $ O\parenv*{\parenv{m-\ell+1}n^{k-1}}=o\parenv{n^k}$.
By \eqref{eq:small-cover} and (a), $\abs*{X\setminus\parenv*{
 F_k\parenv{\bw^+}\cup F_k\parenv{\bw^-}}}
 +\abs{X\cap F_k\parenv{\bw^+}}
 =o\parenv{n^k}$.
Moreover, insertions outside $\bP^-$ account for at most
$o\parenv{n^k}$ words.
Hence, by (b), all but $o\parenv{n^k}$ words in $X$
are obtained from $\bw^-$ by $a-p+1$ deletions and
$b+1$ insertions using only letters in
$\Sig\setminus\set{P_1,\ldots,P_p}$.

Let $r\eqdef q-p$. Since $\abs{X}=\Theta\parenv{n^k}$,
we must have $a\geq p-1\ge 2$ and $r\geq 1$.
Choosing the deletion positions, the insertion positions
and the inserted letters gives
\[
 \begin{aligned}
 \abs{X}\le \binom{m-p}{a-p+1}\binom n{b+1}r^{b+1}
       +o\parenv{n^k}=\frac{r^{b+1}}{\parenv{a-p+1}!\,\parenv{b+1}!}
   n^k+o\parenv{n^k}.
 \end{aligned}
\]
Comparing this with \eqref{eq:small-lower} and using
$\ell= n-o(n)$, we obtain $\frac{a\parenv{q-1}^d}{\parenv{a+1}!\,d!}
 \le
 \frac{r^{b+1}}{\parenv{a-p+1}!\,\parenv{b+1}!}$. The requirement $b\ge a\parenv{q-1}-1\ge ar$ implies for any $0\le i\le p-2$, $b-i-r\parenv{a-i}
 =b-ar+\parenv{r-1}i\ge0$.
Since $b+1=d+p$, the coefficient comparison gives $a\le
 \parenv*{\frac{r}{q-1}}^d
 \frac{r\parenv{a+1}}{b+1}
 \prod_{i=0}^{p-2}\frac{r\parenv{a-i}}{b-i} \leq \frac{r\parenv{a+1}}{b+1}$. Hence $ 2\le a\le\frac{r\parenv{a+1}}{b+1}
 \le\frac{a+1}{a}\le\frac32$, a contradiction.

Thus $X=\emptyset$. By \eqref{eq:common-count}, we have $\cA=E$ and
$A_q\parenv{n,D}=B_q\parenv{n,D}$. If $\bu\ne\bw$ were another center of $\cA$, then
Lemmas~\ref{lem:center-repetitions}
and~\ref{lem:small-intersection} would give $\Theta\parenv{n^D}=\abs{\cA}
 \le\abs{F_D\parenv{\bw}\cap F_D\parenv{\bu}}
 =o\parenv{n^D}$,
a contradiction. Thus $\bw$ is unique, and $a+b=D$, $a-b=m-n$ uniquely determine $a,b$.
\end{proof}

We prove Lemma~\ref{lem:maximum-repetitions}. A long periodic
factor allows distinct sets of edit positions to give the same
output. To measure the resulting loss in the size of the ball,
we compare the number of representations at $\bw$ with the
corresponding count at another center of the same length.

\begin{proof}[Proof of Lemma~\ref{lem:maximum-repetitions}]
We count extra representations of words in $E_{a,b}(\bw)$. For $\bv\in\Sig^m$ and $\by\in E_{a,b}\parenv{\bv}$,
let $\Lambda_{\bv}\parenv{\by}$ consist of all vectors
$\boldsymbol{\lambda}\in[0,m]^n$ representing a way of
obtaining $\by$ from $\bv$ by at most $a$ deletions and
$b$ insertions, where
\[
 \lambda_t=
 \begin{cases}
 i, & \text{if }v_i\text{ is copied to position }t
      \text{ of }\by,\\
 0, & \text{if }y_t\text{ is inserted}.
 \end{cases}
\]
Thus the positive entries of $\boldsymbol{\lambda}$ are
strictly increasing, and
$Z\parenv{\boldsymbol{\lambda}}
\eqdef\abs{\set{t\in[1,n]:\lambda_t=0}}\le b$. Order the vectors lexicographically by
$\parenv{Z\parenv{\boldsymbol{\lambda}},
\lambda_n,\ldots,\lambda_1}$.
For convenience, set $\lambda_0=0$ and $\lambda_{n+1}=m+1$. We will discard $\boldsymbol{\lambda}$ if there exists an earlier
$\boldsymbol{\mu}\in\Lambda_{\bv}\parenv{\by}$ and two
positions $l<r$ copied by $\boldsymbol{\lambda}$, including the endpoints $0,n+1$, such that
\begin{equation}\label{eq:local-alignment}
 \begin{cases}
 \mu_t=\lambda_t, & \text{ if } t\notin(l,r),\\
 \lambda_t\mu_t=0, & \text{ if } l<t<r,
 \end{cases}
\end{equation}
where this two vectors agree outside $(l,r)$
and have no common copy position in $(l,r)$. Thus fix $\boldsymbol{\lambda}\in\Lambda_{\bv}\parenv{\by}$
and let $\boldsymbol{\mu}$ be an earlier vector satisfying
\eqref{eq:local-alignment}.
Outside $(l,r)$, the two vectors agree.
Inside $(l,r)$, whenever $\mu_t>0$, we have $\lambda_t=0$.
Thus the letter $y_t$ inserted by $\boldsymbol{\lambda}$
must equal the letter $v_{\mu_t}$ copied by $\boldsymbol{\mu}$.
Since we may insert $y_t$ whenever $\mu_t=0$, we obtain $\boldsymbol{\mu}\in\Lambda_{\bv}\parenv{\by}$ if and only if $y_t=v_{\mu_t}$ for all $l<t<r$ with $\mu_t>0$. Define $ C=\abs{\set{t:l<t<r,\ \lambda_t>0}}$, $B=\abs{\set{t:l<t<r,\ \lambda_t=0}}$, and $
 A=\lambda_r-\lambda_l-1-C.$ Here $A,B,C$ count the deletions, insertions and copies
of $\boldsymbol{\lambda}$ in $(l,r)$, respectively.
Since $Z\parenv{\boldsymbol{\mu}}
\le Z\parenv{\boldsymbol{\lambda}}$,
the \eqref{eq:local-alignment} and the definition of $C$ give $C\le r-l-1-|\{t:l<t<r,\ \mu_t=0\}| = \abs{\set{t:l<t<r,\ \mu_t>0}}
 \le\abs{\set{t:l<t<r,\ \lambda_t=0}}=B$.
As $\boldsymbol{\lambda}\ne\boldsymbol{\mu}$, we have $B>0$.
Consequently,
\begin{equation}\label{eq:local-span}
 \lambda_r-\lambda_l-1=A+C\le A+B\le D.
\end{equation} 

For each $\boldsymbol{\lambda}\in[0,m]^n$, define
\[
 N_\lambda\parenv{\bv}\eqdef
 \abs*{\set*{\by\in E_{a,b}\parenv{\bv}: \boldsymbol{\lambda}\in\Lambda_{\bv}\parenv{\by},~
 \text{no earlier }\boldsymbol{\mu}\in\Lambda_{\bv}\parenv{\by}
 \text{ satisfies }\eqref{eq:local-alignment}}}.
\]
Since each $\by\in E_{a,b}\parenv{\bv}$ is counted by
$N_\lambda\parenv{\bv}$ for
$\boldsymbol{\lambda}=\min\Lambda_{\bv}\parenv{\by}$,
we have $N\parenv{\bv}\eqdef \sum_{\boldsymbol{\lambda}\in[0,m]^n}
 N_\lambda\parenv{\bv}
 \ge\abs{E_{a,b}\parenv{\bv}}$.

Set $T\eqdef N\parenv{\bw}-\abs{E}$. Then one $\boldsymbol{\lambda}$ contributes to $T$ if $\boldsymbol{\lambda}\in N(\bw)$ and $\boldsymbol{\lambda}\neq \min\Lambda_{\bw}\parenv{\by}$ for $\by\in E_{a,b}\parenv{\bv}$. We construct a word $\by\in E_{a,b}\parenv{\bw}$ and two distinct vectors in $\Lambda_{\bw}\parenv{\by}$,
and show that the larger one contributes to $T$. Choose $1\le x_1<\cdots<x_{a+1}\le m$ and let
$i=x_s$, $j=x_{s+1}$ for some $1\le s\le a$.
Suppose $\bw[i:j]$ has period
$g\le\min\set{q,b+1,j-i}$ and
$w_i\notin\set{w_{i+1},\ldots,w_{i+g-1}}$.
By periodicity, the following two ways of applying one deletion
and $g-1$ insertions to $\bw[i:j]$ yield the same word.
\begin{equation}\label{eq:period-pair}
 \underline{\bw[i+1:i+g-1]}\,\bw[i:j-1]
 =
 \bw[i+1:j]\,\underline{\bw[j-g+1:j-1]},
\end{equation}
where the underlined letters are inserted.
The corresponding vectors on this interval are $\boldsymbol{\lambda}^{(1)}
   =(0^{g-1},i,i+1,\ldots,j-1)$ and $\boldsymbol{\lambda}^{(2)}
   =(i+1,\ldots,j,0^{g-1})$.

In both vectors, delete the letters at
$\set{x_1,\ldots,x_{a+1}}\setminus\set{i,j}$ and insert the same $b-g+1$ additional letters in the common output.
Let $\boldsymbol{\lambda}$ be the larger representation,
corresponding to $\boldsymbol{\lambda}^{(1)}$ for $g\geq 2$ and $\boldsymbol{\lambda}^{(2)}$ for $g=1$.
Let $h_1<\cdots<h_{b-g+1}$ be the indices in $\bw$
such that the additional letters are inserted immediately
before $w_{h_1},\ldots,w_{h_{b-g+1}}$, respectively,
in $\boldsymbol{\lambda}$. We count only those positions:
\[
 \begin{aligned}
 h_{u+1}-h_u&\ge4D &&\text{for all }1\le u\le b-g,\\
 \abs{h_u-x_v}&\ge4D &&\text{for all }u,v,\\
 x_{v+1}-x_v&\ge4D &&\text{for all }1\le v\le a,\ v\ne s.
 \end{aligned}
\]

Suppose an earlier vector $\boldsymbol{\mu}$
satisfies \eqref{eq:local-alignment} for some $l<r$.
By \eqref{eq:local-span}, we have $B>0$, $C\le B$, and $\lambda_r-\lambda_l\le D+1$. 
If $A=0$, both vectors copy all source letters
between $\lambda_l$ and $\lambda_r$.
Since each inserted letter differs from the next copied
letter, $\boldsymbol{\lambda}$ copies each letter
at its earliest possible position, contradicting
the choice of $\boldsymbol{\mu}$. If $A>0$, let $x_v$ be any deletion position in $(l,r)$.
Since $\abs{h_u-x_v}\ge4D>\lambda_r-\lambda_l$
for every $u$, no additional insertion occurs in $(l,r)$.
Thus $B>0$ implies $g\ge2$.
By \eqref{eq:period-pair}, $\boldsymbol{\lambda}$ inserts
$\bw[i+1:i+g-1]$ immediately before $w_i$.
Hence $\abs{x_v-i}\le\lambda_r-\lambda_l<4D$.
The position condition gives $x_v\in\set{i,j}$.
Since $w_i$ is copied, we must have $x_v=j$.
Consequently, $B=g-1<g\le j-i\le C$, contradicting \eqref{eq:local-span}.
Hence $\boldsymbol{\lambda}$ contributes to $T$.

For $1\le g<q$, let $M_g\eqdef\abs*{\set*{i\in[1,m-g]:
w_i=w_{i+g},w_i\notin\set{w_{i+1},\ldots,w_{i+g-1}}}}$.
For each such $i$, take $j=i+g$ and apply
the above construction.
The remaining $a-1$ deletions and $b-g+1$ insertions
have $\Omega\parenv{n^{a-1}}\cdot
 \Omega\parenv{n^{b-g+1}}
 =\Omega\parenv{n^{D-g}}$
choices satisfying the position condition. Conversely, given $\parenv{\by,\boldsymbol{\lambda}}$,
the deletion position $u$ in \eqref{eq:period-pair}
determines
\[
 (i,j)=
 \begin{cases}
 (u,u+1),&g=1,\\
 (u-g,u),&g\ge2.
 \end{cases}
\]
Since $\boldsymbol{\lambda}$ has $a$ deletion positions,
each vector is counted at most $a$ times.
Hence $M_g\cdot\Omega\parenv{n^{D-g}}\le aT$. Consequently, for any $1\le g<q$,
\begin{equation}\label{eq:short-gaps}
 M_g n^{D-g}=O\parenv{T}.
\end{equation}

Recall that $T$ counts the pairs $\parenv{\by,\boldsymbol{\lambda}}$ for which
$\by$ is counted by $N_\lambda\parenv{\bw}$ and
$\boldsymbol{\lambda}\ne\min\Lambda_{\bw}\parenv{\by}$.
For any $\bu\in\Sig^m$, the ball $E_{a,b}\parenv{\bu}$ is an anticode.
Since $\cA$ is maximum,
$\abs{E_{a,b}\parenv{\bu}}\le\abs{\cA}\le\abs{E}+\abs{X}$.
It follows that $ T\le\abs{X}
   +\bigl(N\parenv{\bw}-N\parenv{\bu}\bigr)
   +\bigl(N\parenv{\bu}-\abs{E_{a,b}\parenv{\bu}}\bigr)$.
We will bound the two differences.

Fix $\bu$ and consider a vector $\boldsymbol{\lambda}$ with
$N_\lambda\parenv{\bw}>N_\lambda\parenv{\bu}$. Let $\boldsymbol{\mu}$ range over all earlier vectors satisfying
\eqref{eq:local-alignment} with $\boldsymbol{\lambda}$ and $I_\mu=\set{s:\lambda_s=0<\mu_s}$.
By the criterion following \eqref{eq:local-alignment},
$N_\lambda\parenv{\bv}$ counts the choices of inserted letters
satisfying inequalities $(y_s)_{s\in I_\mu}\ne(v_{\mu_s})_{s\in I_\mu}$ for every such $\bmu$.
Thus we exclude
the choice $y_t=v_{\mu_t}$ for all $t\in I_\mu$.

Start with $\bv=\bw$ and consider the insertion positions from
left to right. At position $t$, replace $w_{\mu_t}$ by $u_{\mu_t}$ for every $\boldsymbol{\mu}$ with $t\in I_\mu$. Since $N_\lambda\parenv{\bw}>N_\lambda\parenv{\bu}$,
the replacement at some position $t$ reduces the number
of choices of inserted letters satisfying all the inequalities.
Thus, for some fixed choice of the other inserted letters,
the number of possible values of $y_t$ decreases. With the other inserted letters fixed, let
\[
 S=\set*{\mu_t:
 \begin{array}{ll}
 t\in I_\mu,\\
 y_s=u_{\mu_s}& \text{ if } s\in I_\mu,\ s<t,\\
 y_s=w_{\mu_s}&\text{ if } s\in I_\mu,\ s>t
 \end{array}}.
\]
By the definition of $S$, the possible values of $y_t$ are $\Sig\setminus\set{w_i:i\in S}$ before the replacement and $ \Sig\setminus\set{u_i:i\in S}$ after the replacement. Since the number of choices for $y_t$ decreases, we have $\abs{\set{w_i:i\in S}}
 <\abs{\set{u_i:i\in S}}\le\abs{S}.$ By the pigeonhole principle, there exist $i,j\in S$
with $i<j$ and $w_i=w_j$.
By the definition of $S$, there exist two earlier vectors
$\boldsymbol{\mu},\boldsymbol{\nu}$ satisfying
\eqref{eq:local-alignment} such that $\lambda_t=0,~
 \mu_t=i<j=\nu_t,~ w_i=w_j.$

We show that these two vectors force at least $j-i+1$
edits in a short interval. Let $(l_1,r_1)$ and $(l_2,r_2)$ be the intervals in
\eqref{eq:local-alignment} corresponding to
$\boldsymbol{\mu}$ and $\boldsymbol{\nu}$, respectively.
Since $\lambda_t=0<\mu_t<\nu_t$, we have
$t\in(l_1,r_1)\cap(l_2,r_2)$.
Define $(l,r)=(l_1,r_1)\cup(l_2,r_2)$.
By \eqref{eq:local-span}, $\lambda_r-\lambda_l
 \le\sum_{i=1}^2\parenv{\lambda_{r_i}-\lambda_{l_i}}
 \le2(D+1)$.

We use the following index bound.
Let $A,B$ count the deletions and insertions of $\boldsymbol{\lambda}$ in $(l,r)$.
Let $\boldsymbol{\rho}$ be $\boldsymbol{\lambda}$ or any earlier vector agreeing
with it outside $(l,r)$. Then $\boldsymbol{\rho}$ has at most $B$
zeros there, so it copies at least as many letters as $\boldsymbol{\lambda}$
and deletes at most $A$. For a copy at $s$, the difference
$\rho_s-\lambda_l-(s-l)$ equals the number of deletions minus
the number of insertions before this copy in $(l,r)$. Thus
\begin{equation}\label{eq:copy-index-range}
 -B\le\rho_s-\lambda_l-(s-l)\le A
 \text{ with }l<s<r,\ \rho_s>0.
\end{equation}

In fact, $\boldsymbol{\mu}$ has at most $B-1$ zeros in $(l,t)$.
Otherwise $\boldsymbol{\mu}$ and $\boldsymbol{\lambda}$ have the same number of zeros,
and $\boldsymbol{\mu}$ has no zero in $[t,r)$. At their last difference
$s\ge t$ we would have $\mu_s>0=\lambda_s$ by
\eqref{eq:local-alignment}, contradicting the order.
Using this improvement for $\boldsymbol{\mu}$ and the upper bound
in \eqref{eq:copy-index-range} for $\boldsymbol{\nu}$ gives $ \lambda_l+t-l-B+1\le i<j\le\lambda_l+t-l+A.$

Since $w_i=w_j$, choose two consecutive occurrences of $w_i$
in $\bw[i:j]$ at distance $g$. Then $g+1\le j-i+1\le A+B\le D$.
For a fixed pair, at least $g+1$ edits of $\boldsymbol{\lambda}$ lie within $2(D+1)$
positions of the pair. These edits have $O\parenv{1}$ choices,
and at most $D-g-1$ edit positions remain free.
For $g<q$ this gives $O\parenv{M_g n^{D-g-1}}=O\parenv{T/n}$
vectors by \eqref{eq:short-gaps}. Let $\mathcal L=\set{\boldsymbol{\lambda}:
N_\lambda\parenv{\bw}>N_\lambda\parenv{\bu}}.$ For $g\ge q$ there are at most
$m$ pairs at distance $g$, giving $O\parenv{n^{D-g}}$ vectors.
Summing over $1\le g<D$ and using $N_\lambda\parenv{\bw}\le q^b$,
we obtain
\[
 \begin{aligned}
 N\parenv{\bw}-N\parenv{\bu}
&\le\sum_{\boldsymbol{\lambda}\in\mathcal L}
 \parenv*{N_\lambda\parenv{\bw}-N_\lambda\parenv{\bu}}\le q^b\abs{\mathcal L}\\
 &=O\parenv*{
 \sum_{g=1}^{q-1}M_g n^{D-g-1}
 +\sum_{g=q}^{D-1}m n^{D-g-1}}=O\parenv*{\frac{T}{n}+n^{D-q}},
 \end{aligned}
\]

Consequently, $ N\parenv{\bw}\le N\parenv{\bu}
 +O\parenv*{{T}/{n}+n^{D-q}}$.

For an integer $D<L\le m$, define
$u_i=\parenv*{i+\floor{i/L}}\bmod q$ for $1\le i\le m$.
To bound $N\parenv{\bu}-\abs{E_{a,b}\parenv{\bu}}$, fix a counted
pair $\parenv{\by,\boldsymbol{\lambda}}$ with $\boldsymbol{\lambda}\ne\min\Lambda_{\bu}\parenv{\by}$.
Choose a shortest interval $(l,r)$ bounded by copy positions of
$\boldsymbol{\lambda}$, allowing $0,n+1$, outside which some earlier
$\boldsymbol{\mu}\in\Lambda_{\bu}\parenv{\by}$ agrees with $\boldsymbol{\lambda}$. If $\lambda_t=\mu_t>0$ for some $l<t<r$, we can use $\boldsymbol{\mu}$ on
either $(l,t)$ or $(t,r)$ and $\boldsymbol{\lambda}$ elsewhere.
If $\boldsymbol{\mu}$ has fewer zeros than $\boldsymbol{\lambda}$ on either side, choose
that side. Otherwise the counts agree on both sides, and we
choose the side containing the last difference. This gives an earlier representation
on a shorter interval, a contradiction. Since $\boldsymbol{\lambda}$ is counted, $\boldsymbol{\mu}$
must violate \eqref{eq:local-alignment}.
Thus both vectors copy at some position in $(l,r)$, and at every
such position they copy from distinct indices. 

Let $A,B$ count the deletions and insertions of $\boldsymbol{\lambda}$ in
$(l,r)$. Whenever $\lambda_t\mu_t>0$ in this interval, write
$\set{\lambda_t,\mu_t}=\set{i,i+h}$ with $h>0$.
Since both vectors represent $\by$, we have $u_i=y_t=u_{i+h}$.
By \eqref{eq:copy-index-range}, $1\le h\le A+B\le D<L$. Hence
\[
 0\equiv u_{i+h}-u_i\equiv
 \begin{cases}
 h,&[i+1,i+h]\cap L\Z=\emptyset,\\
 h+1,&[i+1,i+h]\cap L\Z\ne\emptyset
 \end{cases}
 \pmod q.
\]
In particular, $A+B\ge h\ge q-1$. Let $J=\set{t\in(l,r):\lambda_t\mu_t>0}$.
Partition $J$ into maximal intervals $[x,y]$ satisfying $\parenv{\lambda_{x+j},\mu_{x+j}}
 =\parenv{\lambda_x+j,\mu_x+j}$ for $0\le j\le y-x$.
Thus $h=\abs{\lambda_t-\mu_t}$ is constant on each
such interval. Between two successive intervals, at least one of
the two vectors has an insertion or a deletion.
Since each vector has at most $D$ edits, there are
at most $2D+1$ intervals.
Let $v$ be the length of the longest such interval.
Then $\abs{J}\le(2D+1)v$. Since $\boldsymbol{\mu}$ has at most $B$ zeros in $(l,r)$,
we obtain $\lambda_r-\lambda_l-1=A+\abs{\set{t\in(l,r):\lambda_t>0}}=A+\abs{\set{t\in(l,r):\lambda_t>0,\ \mu_t=0}}
    +\abs{J}\le A+B+(2D+1)v.$

    Let $[x,x+v-1]$ be a longest interval in the above
partition Since $u_{i+j}=u_{i+j+h}$ for $0\le j<v$, we have
\[
 \begin{cases}
 q\mid h:\quad
 A+B\ge q,\quad
 [i+1,i+v+h-1]\cap L\Z=\emptyset,\quad v<L,\\
 q\mid(h+1):\quad
 A+B\ge q-1,\quad
 i+v\le cL\le i+h\text{ for some }c\in\Z,\quad v\le h \leq D.
 \end{cases}
\]
Thus at least $q$ edits lie in $O\parenv{L}$ consecutive
positions, or at least $q-1$ edits lie within $O\parenv{1}$
positions of a multiple of $L$. 
By counting the remaining edits freely and using
$N_\lambda\parenv{\bu}\le q^b$, we obtain
\[
 \begin{aligned}
 N\parenv{\bu}-\abs{E_{a,b}\parenv{\bu}}
 &\le q^b\bigg(
 O\parenv{n}\cdot O\parenv{L^{q-1}}
 \cdot O\parenv{n^{D-q}}+
 O\parenv*{\frac nL}\cdot O\parenv{1}
 \cdot O\parenv{n^{D-q+1}}\bigg)\\
 &=O\parenv*{n^{D-q+1}L^{q-1}
 +\frac{n^{D-q+2}}{L}}.
 \end{aligned}
\]

Taking $L=\ceil{n^{1/q}}$ makes both terms of order $n^{D-q+2-1/q}$.
Substituting in the initial bound gives
$T\le\abs{X}+O\parenv*{T/n+n^{D-q+2-1/q}}$.
Moving the $O\parenv{T/n}$ term to the left gives
\begin{equation}\label{eq:maximum-repetitions}
 T\le\abs{X}+O\parenv*{\frac{\abs{X}}n+n^{D-q+2-1/q}}.
\end{equation}

We show that the first $p$ letters of each such
$\bP$ are distinct. Suppose that $\bP[1:p]$ contains a repeated letter.
Let $g$ be the shortest cyclic distance between two equal letters
in $\bP[1:p]$. Then $g\le p/2<p-1$.
If $g\ge q$, every length-$q$ factor of $\bP$ is a permutation
of $\Sig$. Comparing two consecutive such factors gives
$P_i=P_{i+q}$ for $1\le i\le\ell-q$, contradicting the minimality
of $p$ since $q\le g<p$. Thus $g<q$.
The same pair recurs every $p$ positions, so $M_g=\Omega\parenv{n}$.
But \eqref{eq:short-gaps}, \eqref{eq:maximum-repetitions} and
$\abs{X}=O\parenv{n^{D-p+2}}$ give
\[
 M_g n^{D-g}=O\parenv{T}
 =O\parenv*{n^{D-p+2}+n^{D-q+2-1/q}}
 =o\parenv{n^{D-g+1}},
\]
a contradiction. Thus $\bP[1:p]$ has distinct letters and $p\le q$.
Since $k=D-p+2\ge D-q+2$, we have
$T\le\abs{X}+O\parenv{n^{k-1/q}}$ by \eqref{eq:maximum-repetitions}.

We now bound $T$ from below using \eqref{eq:period-pair}
with $g=p$. Recall that $\ell = \abs{\bP}$, $p\le b+1$ by \eqref{eq:small-cover}
and $k=a+1+d$, where $d=b-p+1$. Choose $k$ positions in $\bP$ at pairwise distance at least
$4D$, and partition them into two sets $\set{x_1<\cdots<x_{a+1}}$ and $ \set{h_1<\cdots<h_d}$.
Since every length-$p$ factor of $\bP$ has distinct letters,
the construction in \eqref{eq:period-pair} applies to every
$\parenv{i,j}=\parenv{x_s,x_{s+1}}$, $1\le s\le a$.

Each additional insertion at $h_u$ has $q-1$ choices. Each resulting pair $\parenv{\by,\boldsymbol{\lambda}}$
contributes to $T$ and uniquely determines these choices.
Indeed, the unique run of $p-1\ge2$ zeros in
$\boldsymbol{\lambda}$ immediately precedes the entry $x_s$.
Together with the $a$ deleted indices, $x_s$ determines
$x_1,\ldots,x_{a+1}$ and $s$.
For each isolated zero $\lambda_t=0$, the pair
$\parenv{\lambda_{t+1},y_t}$ gives the insertion position
and the inserted letter. Since at most $O\parenv{n^{k-1}}$ choices violate the
position condition, we obtain
\[
 \begin{aligned}
 T
 &\ge \parenv*{\binom{\ell}{k}-O\parenv{n^{k-1}}}
 \binom{k}{a+1}a(q-1)^d\\
 &=\frac{a(q-1)^d}{(a+1)!\,d!}\ell^k
 -O\parenv{n^{k-1}}.
 \end{aligned}
\]
Combining this with the upper bound on $T$ gives $\abs{X}\ge
 \frac{a(q-1)^d}{(a+1)!\,d!}\ell^k
 -O\parenv{n^{k-1/q}}$.
\end{proof}
\begin{proof}[Proof of Theorem~\ref{thm:main}]
Fix $q\ge2$ and $D\ge1$, and let $n$ be sufficiently large.
Since every insertion ball $I_D\parenv{\bw}$ has size $J_D$
and every mixed ball has diameter at most $D$, we have
\[
 J_D\le B_q\parenv{n,D}\le A_q\parenv{n,D}.
\]

For $q\ge D+1$, equality holds throughout by
Theorem~\ref{thm:large-alphabet}(i) for $q\ge D+2$,
Theorem~\ref{thm:critical} for $q=D+1\ge3$, and
\cite[Theorem~1]{CCK} for $\parenv{q,D}=\parenv{2,1}$.
In the last case, Theorem~\ref{thm:binary-one} gives the
required recursion. For $q\ge D+2$, only $a=0$ maximizes $c_a$, so every
representation of a maximum family as a mixed ball is an
insertion ball. Distinct centers give distinct balls. Thus there are exactly $q^{n-D}$ maximum families. For $3\le q\le D$, the result is Theorem~\ref{thm:small}.
It remains to consider $q=2$ and $D\ge2$.
By Theorem~\ref{thm:binary}, every maximum family $\cA$ is
a largest mixed ball $E_{a,b}\parenv{\bw}$, so
$A_2\parenv{n,D}=B_2\parenv{n,D}$.
\end{proof}

\bibliographystyle{amsplain}
\bibliography{diameter}

@article{ACZ,
  author       = {Ahlswede, R. and Cai, N. and Zhang, Z.},
  title        = {Diametric theorems in sequence spaces},
  journal      = {Combinatorica},
  volume       = {12},
  pages        = {1--17},
  year         = {1992},
  doi          = {10.1007/BF01191200},
  url          = {https://doi.org/10.1007/BF01191200}
}

@article{AK,
  author       = {Ahlswede, R. and Khachatrian, L. H.},
  title        = {The diametric theorem in {Hamming} spaces---optimal anticodes},
  journal      = {Adv. in Appl. Math.},
  volume       = {20},
  pages        = {429--449},
  year         = {1998},
  doi          = {10.1006/aama.1998.0588},
  url          = {https://doi.org/10.1006/aama.1998.0588}
}

@article{BEY,
  author       = {Bar-Lev, D. and Etzion, T. and Yaakobi, E.},
  title        = {On the size of balls and anticodes of small diameter under the fixed-length {Levenshtein} metric},
  journal      = {IEEE Trans. Inform. Theory},
  volume       = {69},
  pages        = {2324--2340},
  year         = {2023},
  doi          = {10.1109/TIT.2022.3227128},
  url          = {https://yaakobi.net.technion.ac.il/files/2024/02/77_Levenshtein_Ball_IT23.pdf}
}

@mastersthesis{Cullina,
  author       = {Cullina, D.},
  title        = {Constant composition deletion correcting codes},
  school       = {University of Illinois at Urbana--Champaign},
  type         = {{M.S.} thesis},
  year         = {2014},
  url          = {https://www.ideals.illinois.edu/items/73103}
}

@article{CK,
  author       = {Cullina, D. and Kiyavash, N.},
  title        = {An improvement to {Levenshtein}'s upper bound on the cardinality of deletion correcting codes},
  journal      = {IEEE Trans. Inform. Theory},
  volume       = {60},
  pages        = {3862--3870},
  year         = {2014},
  doi          = {10.1109/TIT.2014.2317698},
  url          = {https://doi.org/10.1109/TIT.2014.2317698}
}

@inproceedings{CCK,
  author       = {Cullina, D. and Kulkarni, A. A. and Kiyavash, N.},
  title        = {A coloring approach to constructing deletion correcting codes from constant weight subgraphs},
  booktitle    = {Proc. IEEE Int. Symp. Inform. Theory},
  pages        = {513--517},
  year         = {2012},
  doi          = {10.1109/ISIT.2012.6284242},
  url          = {https://doi.org/10.1109/ISIT.2012.6284242}
}

@misc{CCKlong,
  author       = {Cullina, D. and Kulkarni, A. A. and Kiyavash, N.},
  title        = {Two approaches to the construction of deletion correcting codes: weight partitioning and optimal colorings},
  howpublished = {{arXiv}:1211.4056},
  year         = {2012},
  eprint       = {1211.4056},
  archivePrefix = {arXiv},
  url          = {https://arxiv.org/abs/1211.4056}
}

@article{FF,
  author       = {Frankl, P. and F{\"u}redi, Z.},
  title        = {The {Erd{\H{o}}s--Ko--Rado} theorem for integer sequences},
  journal      = {SIAM J. Algebraic Discrete Methods},
  volume       = {1},
  pages        = {376--381},
  year         = {1980},
  doi          = {10.1137/0601044},
  url          = {https://doi.org/10.1137/0601044}
}

@article{FT,
  author       = {Frankl, P. and Tokushige, N.},
  title        = {The {Erd{\H{o}}s--Ko--Rado} theorem for integer sequences},
  journal      = {Combinatorica},
  volume       = {19},
  pages        = {55--63},
  year         = {1999},
  doi          = {10.1007/s004930050045},
  url          = {https://doi.org/10.1007/s004930050045}
}

@article{HR,
  author       = {Hirschberg, D. S. and R{\'e}gnier, M.},
  title        = {Tight bounds on the number of string subsequences},
  journal      = {J. Discrete Algorithms},
  volume       = {1},
  pages        = {123--132},
  year         = {2000},
  url          = {https://ics.uci.edu/~dhirschb/pubs/JDA.pdf}
}

@article{HKP,
  author       = {Huang, H. and Klurman, O. and Pohoata, C.},
  title        = {On subsets of the hypercube with prescribed {Hamming} distances},
  journal      = {J. Combin. Theory Ser. A},
  volume       = {171},
  pages        = {105156},
  year         = {2020},
  doi          = {10.1016/j.jcta.2019.105156},
  url          = {https://doi.org/10.1016/j.jcta.2019.105156}
}

@article{Kleitman,
  author       = {Kleitman, D. J.},
  title        = {On a combinatorial conjecture of {Erd{\H{o}}s}},
  journal      = {J. Combin. Theory},
  volume       = {1},
  pages        = {209--214},
  year         = {1966},
  doi          = {10.1016/S0021-9800(66)80027-3},
  url          = {https://doi.org/10.1016/S0021-9800(66)80027-3}
}

@article{LL,
  author       = {Liron, Y. and Langberg, M.},
  title        = {A characterization of the number of subsequences obtained via the deletion channel},
  journal      = {IEEE Trans. Inform. Theory},
  volume       = {61},
  pages        = {2300--2312},
  year         = {2015},
  doi          = {10.1109/TIT.2015.2413958},
  url          = {https://doi.org/10.1109/TIT.2015.2413958}
}

\end{document}